\documentclass[10pt,letterpaper]{article}
\usepackage{amsmath,amssymb,mathrsfs}
\usepackage{amsthm}
\usepackage{graphicx}
\usepackage{geometry}

\numberwithin{equation}{section}

\newtheorem{theorem}{Theorem}[section]
\newtheorem{lemma}{Lemma}[section]
\newtheorem{property}{Property}[section]
\newtheorem{definition}{Definition}[section]
\newtheorem{remark}{Remark}[section]

\newcommand{\Dg}{{}_{0}^{c}\mathbf{D}_{t}^{\psi,(\gamma_1,\gamma_2)}}
\newcommand{\Dgt}{{}_{0}^{c}\tilde{\mathbf{D}}_{t}^{\psi,(\gamma_1,\gamma_2)}}
\newcommand{\Ig}{{}_{0}^{c}\mathbf{I}_{t}^{\psi,(\gamma_1,\gamma_2)}}
\newcommand{\IgT}{{}_{0}^{c}\mathbf{I}_{T}^{\psi,(\gamma_1,\gamma_2)}}

\title{\bf Existence of weak solutions for the distributed order time-fractional Navier--Stokes equations}

\author{
  YongDo Ri\thanks{Corresponding author. Email: ydri0609@163.com},\\
  KwangHyok Kim,\\
  HuiChol Choe\\[6pt]
  \small Faculty of Mathematics, Kim Il Sung University, Pyongyang,\\
  \small Democratic People's Republic of Korea
}
\date{}

\begin{document}

\maketitle

\begin{abstract}
This paper studies the distributed order time-fractional Navier--Stokes equations, which are used to model ultra-slow diffusion processes in fluids. We establish some useful properties of the distributed order fractional calculus and use them to prove the local existence of solutions to the initial value problem for a system of distributed order nonlinear fractional ordinary differential equations. Then, by the Galerkin method, under the order assumptions $0<\gamma_1<\gamma_2<1$ and $\gamma_1>\frac12$, we prove the existence of weak solutions to the distributed order time-fractional Navier--Stokes equations in spatial dimensions $n<4$, and uniqueness of such weak solutions only in the two-dimensional case; uniqueness in the three-dimensional case is not established in this paper.

\medskip
\noindent\textbf{Keywords:} Distributed order fractional differential equations; Navier--Stokes equations; Galerkin approximation; weak solutions; uniqueness.
\end{abstract}

\bigskip

\section{Introduction}

Since fractional differential equations (FDEs) serve as useful tools to model many problems in fields such as physics, biology, fluid mechanics, and finance, many researchers have focused on them.\cite{1,2,3} In the classical diffusion process, the mean-square displacement of diffusive particles behaves like $c\cdot t$ for $t\rightarrow\infty$, and the process is described by the classical diffusion equation. In contrast, anomalous diffusion in amorphous semiconductors and highly porous media behaves like $c\cdot t^{\alpha}$, and the process is described by fractional differential equations.

However, fractional differential equations reflecting only a single power law $c\cdot t^{\alpha}$ are not sufficient to describe some complex phenomena. In physics, many studies treat ultra-slow diffusion, in which the mean-square displacement grows logarithmically; such diffusion is seen in polymer physics and in models of a particle's motion in a quenched random force field. To explain this phenomenon, the distributed order fractional derivative, which reflects a mixture of several power laws, should be used \cite{4}. Distributed order FDEs also arise in fields such as viscoelasticity \cite{5} and dielectric induction \cite{6}, and this topic has attracted considerable attention. For more details, one can see \cite{5,6,7,8,9,10,11,12} and the references therein.

The Navier--Stokes equations are an important tool for modeling many practical problems in fluid mechanics, aeronautics, meteorology, plasma physics, the petroleum industry, and other fields. Extensive research has been carried out, and many qualitative and quantitative results, such as the existence of weak, strong, and mild solutions and various analytical and numerical methods, have been obtained \cite{13,14,15,16,17,18,19,20,21,22,23,24,25}.

In recent years, the time-fractional Navier--Stokes equations have attracted considerable attention, since fractional differential equations are suitable for simulating anomalous diffusion in fractal media. The existence and regularity of mild solutions are discussed in \cite{23}, and the existence and uniqueness of weak solutions are studied in \cite{24}. The authors of \cite{25} studied the local existence of weak solutions to the Cauchy problem for fractional Navier--Stokes equations in Sobolev spaces. More recently, the existence and approximation of weak solutions by the Faedo--Galerkin method were studied in \cite{29}, and H\"older continuity of solutions was established in \cite{28}. The Cauchy problem for time-space fractional incompressible Navier--Stokes equations was considered in \cite{30}, and fractional generalizations of the Navier--Stokes equations were proposed in \cite{31}. Mild solutions involving MHD effects, fuzzy local and global solutions, and mild solutions under gravitational forcing were studied in \cite{34,35,36}, respectively; these works establish the local and global existence, uniqueness, and regularity of mild solutions for single-order Caputo time-fractional models in appropriate fractional Sobolev spaces. We also refer to \cite{32,33} for recent results on the energy equality and the inviscid limit of the fractional Navier--Stokes equations. However, most of these studies focus on numerical and analytical aspects, and relatively few results on the existence, uniqueness and regularity of solutions are available.

To the best of our knowledge, however, no study has been devoted to the distributed order time-fractional Navier--Stokes equations.

Compared with the single-order time-fractional Navier--Stokes equations studied in \cite{23,24,29,30}, the distributed order case brings new mathematical difficulties: the kernel of the distributed order fractional calculus is no longer a pure power kernel, and the standard power-type estimates used in the single-order case do not apply directly. In this paper, we overcome these difficulties by establishing two-sided bounds for the kernel of the distributed order fractional integral operator (Property 3.2), by proving distributed order analogues of the fractional integration-by-parts inequalities (Lemmas 4.1 and 4.2), and by constructing suitable Hilbert spaces based on the distributed order derivative in time (Theorems 4.1 and 4.2). These ingredients are new and play a key role in the compactness argument of Section 4.

More precisely, the single-order models in \cite{23,24,29,30,34,35,36} are driven by a fixed Caputo derivative of order $\alpha\in(0,1)$, for which the resolvent kernel is a pure power law; their existence and uniqueness arguments rely on power-type seminorms and on Mittag--Leffler (or mild-solution) semigroup estimates. In the present distributed order formulation the derivative is a superposition $\int_{\gamma_1}^{\gamma_2}\psi(\alpha)\,{}_0^c\mathbf D_t^\alpha\,d\alpha$, and the associated integral kernel is a mixture of power laws rather than a single power function. Consequently, the mild-solution framework based on Mittag--Leffler operators does not carry over directly, and we instead develop a weak-solution theory built on two-sided kernel bounds, distributed order integration-by-parts inequalities, and Galerkin compactness. The existence result below covers weak solutions in spatial dimensions $n<4$, whereas uniqueness is established only in the two-dimensional case; this differs from the mild-solution results of \cite{34,35,36}, which address local and global mild solutions in fractional Sobolev spaces under a single fixed order.

The main difficulties are the absence of existence results for the system of distributed order nonlinear fractional ordinary differential equations, the need for a suitable concept of weak solution, the construction of appropriate function spaces, and the derivation of the estimates required by the Galerkin approximation.

In this paper, we study the existence of weak solutions to the Navier--Stokes equations with a generalized distributed order fractional derivative in time. The problem under consideration is as follows.
\begin{equation}
\Dg u - \nu\Delta u + (u\cdot\nabla)u = -\nabla p + f,\quad x\in\Omega,\ t\in[0,T],
\label{eq:1.1}
\end{equation}
\begin{equation}
\nabla\cdot u = 0,\quad (t,x)\in[0,T]\times\Omega,
\label{eq:1.2}
\end{equation}
\begin{equation}
u(t,x) = 0,\quad (t,x)\in[0,T]\times\partial\Omega,
\label{eq:1.3}
\end{equation}
\begin{equation}
u(0,x) = u_0(x),\quad x\in\Omega,
\label{eq:1.4}
\end{equation}
where $\Omega\subset\mathbf{R}^{n}$ is a bounded open set with smooth boundary. $u=(u_1(t,x),\cdots,u_n(t,x))$ denotes the velocity field of the fluid at a point $x\in\Omega$ and time $t>0$, and $\nu>0$ and $p=p(t,x)$ are the viscosity and pressure of the fluid, respectively. $f=(f_1(t,x),\cdots,f_n(t,x))$ is the external force and $u_0(x)=(u_{01}(x),\cdots,u_{0n}(x))$ is the initial velocity. $\Dg u$ is the generalized distributed order fractional derivative of $u$.

The rest of this paper is organized as follows. Section 2 collects the definitions and lemmas needed in the sequel. In Section 3, we prove some properties of distributed order calculus and use them to establish the existence of a solution to the initial value problem for a system of distributed order ordinary differential equations. In Section 4, we derive a weak formulation of the distributed order time-fractional Navier--Stokes equations and, using the results of Section 3, prove the existence and boundedness of the Galerkin approximation and the existence of weak solutions to problem \eqref{eq:1.1}--\eqref{eq:1.4}; in the two-dimensional case, under the additional regularity stated in Theorem 4.6, we also prove their uniqueness.

\section{Preliminaries}

In this section, we collect the definitions and lemmas needed in the sequel.

First, we recall some function spaces.

Let $X$ be a Banach space, and let $C([0,T];X)$ be the space of continuous functions from $[0,T]$ to $X$. For any $f\in C([0,T];X)$, the norm is
\[
\|f\|_{C([0,T];X)}:=\underset{t\in[0,T]}{\mathrm{Sup}}\|f(t)\|_X.
\]
$AC([0,T];X)$ is the space of absolutely continuous functions from $[0,T]$ to $X$.

Moreover, $C^1([0,T];X)$ is the space of continuously differentiable functions from $[0,T]$ to $X$, and for $1\leq p<+\infty$, $L^p(0,T;X)$ is the space of $L^p$-integrable functions from $[0,T]$ to $X$, where the norm
\[
\|f\|_{L^p(0,T;X)}:=\left(\int_{0}^{T}\|f(t)\|_X^p\,dt\right)^{1/p}
\]
is defined, and $L^{\infty}(0,T;X)$ is the space of essentially bounded functions from $[0,T]$ to $X$, where the norm
\[
\|f\|_{L^{\infty}(0,T;X)}:=\underset{[0,T]}{\mathrm{Esssup}}\|f(t)\|_X
\]
is defined.

\begin{definition}[\textbf{regularized Caputo fractional derivative}] \cite{1,27} The left-sided regularized Caputo fractional derivative of order $\alpha$ of a function $u\in C([0,T];X)$ is defined by:
\[
{}_{0}^{c}\mathbf{D}_{t}^{\alpha}u(t):=\frac{1}{\Gamma(1-\alpha)}\left[\frac{d}{dt}\int_{0}^{t}(t-s)^{-\alpha}u(s)\,ds-t^{-\alpha}u(0)\right],\quad 0<t\leq T,\ 0<\alpha<1.
\]
\end{definition}

\begin{definition}[\textbf{non-regularized Caputo fractional derivative}] \cite{1} The left-sided Caputo fractional derivative of order $\alpha$ of a function $u\in AC[0,T]$ is defined by:
\[
{}_{0}^{c}\mathbf{D}_{t}^{\alpha}u(t):=\frac{1}{\Gamma(1-\alpha)}\int_{0}^{t}(t-s)^{-\alpha}u'(s)\,ds,\quad 0<\alpha<1.
\]
\end{definition}

\begin{definition}[\textbf{left-sided Caputo distributed order fractional derivative}] \cite{7} The left-sided Caputo distributed order fractional derivative of a function $u\in C([0,T];X)$ is defined by:
\begin{equation}
\Dg u(t):=\int_{\gamma_1}^{\gamma_2}\psi(\alpha)\ {}_{0}^{c}\mathbf{D}_{t}^{\alpha}u(t)\,d\alpha,
\label{eq:2.1}
\end{equation}
where $\psi\in C[\gamma_1,\gamma_2]$, $\psi(\alpha)\geq 0$ on $[\gamma_1,\gamma_2]$, $\int_{\gamma_1}^{\gamma_2}\psi(\alpha)\,d\alpha=1$, and $0<\gamma_1<\gamma_2<1$; in the existence and compactness arguments of Sections 3 and 4 we additionally assume $\gamma_1>\frac12$.
\end{definition}

In \cite{4}, the authors presented a definition generalizing the distributed order fractional derivative \eqref{eq:2.1}.

\begin{definition}[\textbf{generalized distributed order fractional derivative}] \cite{4}
\begin{equation}
\Dg u(t)=\frac{d}{dt}\int_{0}^{t}k_d(t-s)u(s)\,ds-k_d(t)u(0),\quad t>0,
\label{eq:2.2}
\end{equation}
where $k_d(t)=\int_{\gamma_1}^{\gamma_2}\frac{\psi(\alpha)}{\Gamma(1-\alpha)}t^{-\alpha}\,d\alpha$, $\psi\in C[\gamma_1,\gamma_2]$, $\psi(\alpha)\geq 0$ on $[\gamma_1,\gamma_2]$, $\int_{\gamma_1}^{\gamma_2}\psi(\alpha)\,d\alpha=1$, and $0<\gamma_1<\gamma_2<1$; in the existence and compactness arguments of Sections 3 and 4 we additionally assume $\gamma_1>\frac12$. The restriction $\gamma_2<1$ is imposed throughout: since $\Gamma(1-\alpha)$ is singular at $\alpha=1$, the factor $1/\Gamma(1-\alpha)$ is bounded on $[\gamma_1,\gamma_2]$ only when $\gamma_2<1$; the borderline $\gamma_2=1$ would make the kernel $k_d$ and the terms $\Gamma(1-\gamma_2)$ in Property 3.2(i) divergent.
\end{definition}

\begin{definition}[\textbf{non-regularized Caputo distributed order derivative, kernel form}] \cite{7} The non-regularized Caputo distributed order fractional derivative of $u\in AC([0,T];X)$ is defined by:
\[
\Dgt u(t):=\int_{0}^{t}k_d(t-s)u'(s)\,ds,
\]
where $\psi\in C[\gamma_1,\gamma_2]$, $\psi(\alpha)\geq 0$ on $[\gamma_1,\gamma_2]$, $\int_{\gamma_1}^{\gamma_2}\psi(\alpha)\,d\alpha=1$, and $0<\gamma_1<\gamma_2<1$; in the existence and compactness arguments of Sections 3 and 4 we additionally assume $\gamma_1>\frac12$.
\end{definition}

For absolutely continuous functions $u$, the kernel form in Definition 2.5 coincides with the left-sided derivative in Definition 2.3, since both reduce to the same weighted average of the standard Caputo derivatives.

If $u\in AC([0,T];X)$, then $\Dg u=\Dgt u$.\cite{4}

\begin{definition}[\textbf{distributed order fractional integral}] \cite{4}
\begin{equation}
\Ig f(t):=\int_{0}^{t}k_i(t-\tau)f(\tau)\,d\tau,\quad t>0,
\label{eq:2.3}
\end{equation}
where
\[
k_i(t):=\frac{1}{\pi}\int_{0}^{+\infty}e^{-rt}\,\mathrm{Im}\left(\frac{1}{B(re^{-i\pi})}\right)dr,\quad B(s):=\int_{\gamma_1}^{\gamma_2}\psi(\alpha)s^{\alpha}\,d\alpha.
\]
\end{definition}

\begin{remark}
If $f\in L^1(0,T)$, then $\Ig f\in C[0,T]$ and $\Ig f(0)=0$. For more details, see the proof of Theorem 3.1.
\end{remark}

\begin{remark} \cite{4} For $f\in L^1(0,T)$, put $g=\Ig f$. Then $g\in C[0,T]$, $g(0)=0$, and the convolution $k_d*g$ is absolutely continuous with $(k_d*g)(t)=\int_0^t f(\tau)\,d\tau$; hence $g$ belongs to the domain of the regularized distributed order derivative, and $\Dg g=f$ almost everywhere on $(0,T)$. The composition identity $\Dg\circ\Ig=I$ is understood in this a.e.~sense on $L^1(0,T)$.
\end{remark}

\begin{lemma} \cite{26} Let $F(s)$ be an analytic function having no singularities in the cut plane $\mathbf{C}/\mathbf{R}_{-}$.
\begin{enumerate}
\item[(\textit{i})] $\overline{F(s)}=F(\overline{s}),\ s\in\mathbf{C}$.
\item[(\textit{ii})] The limiting values $F^{\pm}(t):=\lim_{\phi\to\pi-0}F(te^{\pm i\phi})$ exist for almost all $t>0$, and $F^{+}(t)=\overline{F^{-}(t)}$.
\item[(\textit{iii})] $F(s)=o(1)$ for $|s|\to\infty$ and $F(s)=o\left(\frac{1}{|s|}\right)$ for $|s|\to 0$, uniformly in any sector $|\arg(s)|<\pi-\eta,\ 0<\eta<\pi$.
\item[(\textit{iv})] There exists $\varepsilon>0$ such that for every $\pi-\varepsilon<\phi\leq\pi$,
\[
\frac{F(re^{\pm i\phi})}{1+r}\in L^1(\mathbf{R}_+),\quad |F(re^{\pm i\phi})|\leq a(r),
\]
where $a(r)$ does not depend on $\phi$ and for any $\delta>0$, $a(r)e^{-\delta r}\in L^1(\mathbf{R}_+)$.
\end{enumerate}
Then, we have
\[
f(t)=L^{-1}[F(s);\ t]=\frac{1}{\pi}\int_{0}^{+\infty}e^{-rt}\,\mathrm{Im}(F(re^{-i\pi}))\,dr.
\]
\end{lemma}

\section{Initial value problem for a system of distributed order nonlinear fractional ordinary differential equations}

In this section, we verify some properties of distributed order calculus and then use them to show the existence of solutions to the initial value problem for a system of distributed order nonlinear fractional ordinary differential equations.

For convenience, we introduce the following notation.
\[
p(r,\varphi):=\int_{\gamma_1}^{\gamma_2}\psi(\alpha)r^{\alpha}\cos(\alpha\varphi)\,d\alpha,\quad q(r,\varphi):=\int_{\gamma_1}^{\gamma_2}\psi(\alpha)r^{\alpha}\sin(\alpha\varphi)\,d\alpha,\quad \varphi\in(-\pi,\pi],\ r\in\mathbf{R}_+.
\label{notation:pq}
\]

First, we give some properties of $k_i(t)$ in the distributed order integral operator \eqref{eq:2.3}.

\begin{property}
$k_i(\tau)=L^{-1}\left[\frac{1}{B(s)};\tau\right].$
\end{property}

\begin{proof}
We first verify that $B(s)$ does not vanish in the cut plane $\mathbf{C}/\mathbf{R}_{-}$, which is required so that $F(s):=1/B(s)$ is analytic there. Write $s=re^{i\varphi}$, $r>0$, $|\varphi|<\pi$. Then
\[
B(s)=p(r,\varphi)-i\,q(r,\varphi),
\]
with $p,q$ as in \eqref{notation:pq}. If $\varphi=0$, then $q(r,0)=0$ and $p(r,0)=\int_{\gamma_1}^{\gamma_2}\psi(\alpha)r^{\alpha}\,d\alpha>0$, because $\psi\geq 0$ and $\int_{\gamma_1}^{\gamma_2}\psi(\alpha)\,d\alpha=1$; hence $B(s)>0$. If $\varphi\neq 0$, then for every $\alpha\in(\gamma_1,\gamma_2)\subset(0,1)$, the angle $\alpha\varphi$ has the same sign as $\varphi$, so that $\sin(\alpha\varphi)$ has the same sign as $\varphi$ and is strictly positive (respectively negative) on a set of positive $\psi$-measure. Consequently $q(r,\varphi)\neq 0$, and therefore $B(s)=p(r,\varphi)-i\,q(r,\varphi)\neq 0$. Thus $B(s)\neq 0$ throughout the cut plane, and $1/B(s)$ is analytic there.

For $F(s):=1/B(s)$, it remains to prove that the assumptions of Lemma 2.1 are satisfied.

Using the notation $s=te^{-i\varphi}$, since $B(s)=p(t,\varphi)-i\cdot q(t,\varphi)$, we have $\overline{B(s)}=B(\overline{s})$. That is, the assumption (i) of Lemma 2.1 is satisfied.

Since
\[
F(s)=1/B(s)=\frac{p(t,\varphi)+iq(t,\varphi)}{p^2(t,\varphi)+q^2(t,\varphi)},
\]
we obtain $F^{-}(t)=\lim_{\varphi\to\pi-0}F(te^{-i\varphi})=\overline{F^{+}(t)}$. Consequently, the assumption (ii) of Lemma 2.1 is fulfilled.

Let us now verify that the assumption (iii) of Lemma 2.1 is satisfied.

Let $|\varphi|=|\arg s|<\pi-\eta$, $0<\eta<\pi$.

If $\arg s\neq 0$, then obviously $|q(1,\varphi)|\neq 0$, while if $\arg s=0$, then $q(1,\varphi)=0$ and $p(1,\varphi)=1$. Accordingly, denoting $m(\varphi)$ by
\[
m(\varphi):=\max\left\{1,\frac{1}{|q(1,\varphi)|}\right\},
\]
for $t>1$, we obtain
\[
0\leq|F(s)|=\frac{1}{\sqrt{p^{2}(t,\varphi)+q^{2}(t,\varphi)}}\leq m(\varphi)t^{-\gamma_1}\to 0,\quad t\to+\infty.
\]
That is, $F(s)=o(1)$, $|s|\to\infty$ and also since
\[
\frac{|F(s)|}{\frac{1}{|s|}}=|s|\cdot|F(s)|=\frac{t}{\sqrt{p^{2}(t,\varphi)+q^{2}(t,\varphi)}}\leq m(\varphi)t^{1-\gamma_1}\to 0,\quad |s|\to 0,
\]
we get
\[
F(s)=o\left(\frac{1}{|s|}\right),\quad |s|\to 0.
\]

We have thus seen that the assumption (iii) of Lemma 2.1 is satisfied.

Finally, we check the assumption (iv) of Lemma 2.1. For $\varphi\in\left[\frac{\pi}{2},\pi\right]$,
\[
\int_{0}^{+\infty}\left|\frac{F(re^{\pm i\varphi})}{1+r}\right|dr=\int_{0}^{+\infty}\frac{1}{1+r}\frac{1}{\sqrt{p^{2}(r,\varphi)+q^{2}(r,\varphi)}}dr\leq m(\varphi)\int_{0}^{+\infty}\frac{1}{1+r}\frac{1}{r^{\gamma_1}}dr\leq const,
\]
so the first condition of (iv) is fulfilled.

Denoting $M$ by
\[
M:=\max_{\varphi\in\left[\frac{\pi}{2},\pi\right]}\frac{1}{|q(1,\varphi)|}<+\infty,
\]
we get
\[
\left|F(re^{\pm i\varphi})\right|=\frac{1}{\sqrt{p^{2}(r,\varphi)+q^{2}(r,\varphi)}}\leq\frac{1}{|q(1,\varphi)|}r^{-\gamma_1}\leq M\cdot r^{-\gamma_1}.
\]
For any $\delta>0$,
\[
\int_{0}^{+\infty}r^{-\gamma_1}e^{-\delta\cdot r}\,dr=\frac{1}{\delta}\Gamma(1-\gamma_1)<+\infty.
\]
So the second condition of (iv) is also satisfied.

Therefore, from Lemma 2.1, the conclusion of the property follows.
\end{proof}

From Property 3.1, we can express the distributed order fractional integral \eqref{eq:2.3} as follows.
\begin{equation}
\Ig f(t)=\frac{1}{\pi}\int_{0}^{t}f(t-\tau)\int_{0}^{+\infty}e^{-r\cdot\tau}\frac{q(r,\pi)}{p^{2}(r,\pi)+q^{2}(r,\pi)}\,dr\,d\tau.
\label{eq:3.1}
\end{equation}

\begin{remark}
Under the assumptions $\psi\in C[\gamma_1,\gamma_2]$, $\psi\geq 0$, $\int_{\gamma_1}^{\gamma_2}\psi(\alpha)\,d\alpha=1$ and $0<\gamma_1<\gamma_2<1$, the kernel $k_i$ defining $\Ig$ is locally integrable on $(0,T]$. The two-sided estimates in Property 3.2 justify the standard fractional convolution mapping properties: $\Ig$ sends $L^1(0,T)$ into $C[0,T]$ (Remark 2.1), and, when $\gamma_1>\frac12$, it sends $L^2(0,T;X)$ into $C[0,T;X]$ (Theorem 3.3). These integrability and continuity properties are the ones used throughout the existence arguments below.
\end{remark}

\begin{property}
For any $t\in(0,T]$, we have
\begin{enumerate}
\item[(\textit{i})] $k_i(t)\leq\frac{1}{\pi}\frac{1}{q(1,\pi)}\cdot\left(\Gamma(1-\gamma_1)t^{\gamma_1-1}+\Gamma(1-\gamma_2)t^{\gamma_2-1}\right)$.
\item[(\textit{ii})] $k_i(t)\geq\frac{\rho\cdot e^{-T}}{\gamma_2-2\gamma_1+1}$, where $\rho:=\int_{\gamma_1}^{\gamma_2}\psi(\alpha)\sin(\alpha\pi)\,d\alpha/2$.
\end{enumerate}
\end{property}

\begin{proof}
Set
\[
S:=\int_{\gamma_1}^{\gamma_2}\psi(\alpha)\sin(\alpha\pi)\,d\alpha=q(1,\pi)>0.
\]
The positivity $S>0$ follows from $\psi\geq 0$, $\int\psi=1$, and $\sin(\alpha\pi)>0$ for $\alpha\in(0,1)$.

(\textit{i}) Since $|B|^2=p^2+q^2\geq q^2$, we have $q(r,\pi)/|B(r,\pi)|^2\leq 1/q(r,\pi)$. The power factors in $q(r,\pi)$ are bounded separately on the two ranges of $r$. If $0<r<1$, then $r^\alpha\geq r^{\gamma_2}$ for $\alpha\leq\gamma_2$, so $q(r,\pi)\geq S r^{\gamma_2}$. If $r\geq 1$, then $r^\alpha\geq r^{\gamma_1}$ for $\alpha\geq\gamma_1$, so $q(r,\pi)\geq S r^{\gamma_1}$. Hence
\[
\frac{q(r,\pi)}{p^2(r,\pi)+q^2(r,\pi)}
\leq
\begin{cases}
S^{-1}r^{-\gamma_2},&0<r<1,\\
S^{-1}r^{-\gamma_1},&r\geq 1.
\end{cases}
\]
Integrating against $e^{-rt}$ and using the Gamma integral $\int_0^\infty e^{-rt}r^{-\beta}\,dr=\Gamma(1-\beta)t^{\beta-1}$ for $0<\beta<1$, we obtain
\[
\begin{aligned}
k_i(t)&\leq\frac{1}{\pi S}\int_{0}^{1}e^{-r\cdot t}r^{-\gamma_2}\,dr+\frac{1}{\pi S}\int_{1}^{+\infty}e^{-r\cdot t}r^{-\gamma_1}\,dr\\
&\leq\frac{1}{\pi q(1,\pi)}\cdot\left(\Gamma(1-\gamma_1)t^{\gamma_1-1}+\Gamma(1-\gamma_2)t^{\gamma_2-1}\right).
\end{aligned}
\]

(\textit{ii}) For $0<r<1$, the inequalities $r^{\gamma_2}\leq r^\alpha\leq r^{\gamma_1}$ hold for $\alpha\in[\gamma_1,\gamma_2]$. Therefore
\[
q(r,\pi)\geq S r^{\gamma_2},\qquad
|p(r,\pi)|\leq r^{\gamma_1},\qquad q(r,\pi)\leq S r^{\gamma_1}.
\]
Since $|p|\leq r^{\gamma_1}$ and $q\leq S r^{\gamma_1}\leq r^{\gamma_1}$, we have
\[
p^2(r,\pi)+q^2(r,\pi)\leq 2r^{2\gamma_1}.
\]
Combining the numerator lower bound and the denominator upper bound,
\[
\frac{q(r,\pi)}{p^2(r,\pi)+q^2(r,\pi)}\geq\frac{S r^{\gamma_2}}{2r^{2\gamma_1}}=\rho\cdot r^{\gamma_2-2\gamma_1},
\qquad \rho:=\frac{S}{2}.
\]
Therefore,
\[
\begin{aligned}
k_i(\tau)&=\int_{0}^{1}e^{-r\cdot\tau}\frac{q(r,\pi)}{p^2(r,\pi)+q^2(r,\pi)}\,dr+\int_{1}^{+\infty}e^{-r\cdot\tau}\frac{q(r,\pi)}{p^2(r,\pi)+q^2(r,\pi)}\,dr\\
&\geq\int_{0}^{1}e^{-r\cdot\tau}\frac{q(r,\pi)}{p^2(r,\pi)+q^2(r,\pi)}\,dr\geq\rho\cdot\int_{0}^{1}e^{-r\cdot\tau}r^{\gamma_2-2\gamma_1}\,dr\\
&\geq\rho\cdot e^{-T}\int_{0}^{1}r^{\gamma_2-2\gamma_1}\,dr=\frac{\rho\cdot e^{-T}}{\gamma_2-2\gamma_1+1}.
\end{aligned}
\]
The last integral is finite precisely when $\gamma_2-2\gamma_1+1>0$. Under the standing range $0<\gamma_1<\gamma_2<1$ this condition is automatic, since $\gamma_2-2\gamma_1+1>\gamma_1-2\gamma_1+1=1-\gamma_1>0$.
This ends the proof.
\end{proof}

In the following theorem, we give the solution formula for the initial value problem of the linear distributed order fractional differential equation.

\begin{theorem}
For any $f$ satisfying $f\in L^1(0,T)$ and $x_0\in\mathbf{R}$, $x(t)$ determined by
\begin{equation}
x(t)=x_0+\Ig f(t),\quad t\in\mathbf{R}_+
\label{eq:3.2}
\end{equation}
is a solution of the initial value problem for the distributed order FDE
\begin{equation}
\begin{cases}
\Dg x(t)=f(t),\\
x(0)=x_0.
\end{cases}
\label{eq:3.3}
\end{equation}
\end{theorem}

\begin{proof}
For any $t\in(0,T]$, from (i) of Property 3.2, we have
\[
\begin{aligned}
|\Ig f(t)|&\leq\int_{0}^{t}|k_i(t-\tau)|\cdot|f(\tau)|\,d\tau\\
&\leq\frac{\Gamma(1-\gamma_1)}{\pi\cdot q(1,\pi)}\int_{0}^{t}(t-\tau)^{\gamma_1-1}\cdot|f(\tau)|\,d\tau+\frac{\Gamma(1-\gamma_2)}{\pi\cdot q(1,\pi)}\int_{0}^{t}(t-\tau)^{\gamma_2-1}\cdot|f(\tau)|\,d\tau.
\end{aligned}
\]
Accordingly, for any $f\in L^1(0,T)$, $g:=\Ig f(t)$ is defined on $[0,T]$, $g\in C[0,T]$ and $g(0)=0$. Namely, $x(t)$ determined by \eqref{eq:3.2} satisfies the initial condition $x(0)=x_0$ of \eqref{eq:3.3}.

It remains to verify that $g$ belongs to the domain of $\Dg$ and that the equation holds there. By Property 3.1, $\mathcal{L}[k_i;s]=1/B(s)$, while $\mathcal{L}[k_d;s]=B(s)/s$ (see the proof of Theorem 3.2). Taking Laplace transforms of $g=k_i*f$ gives
\[
\mathcal{L}[g;s]=\frac{1}{B(s)}\mathcal{L}[f;s],
\]
and therefore
\[
\mathcal{L}[k_d*g;s]=\frac{B(s)}{s}\cdot\frac{1}{B(s)}\mathcal{L}[f;s]=\frac{1}{s}\mathcal{L}[f;s],
\]
which means $(k_d*g)(t)=\int_0^t f(\tau)\,d\tau$. This convolution is absolutely continuous, so that $g$ lies in the domain of the regularized distributed order derivative in Definition 2.4. Since $g(0)=0$, Definition 2.4 gives
\[
\Dg g=(k_d*g)'(t)-k_d(t)g(0)=f(t)\quad\text{a.e. on }(0,T).
\]
As $x=x_0+g$ and $\Dg x_0=0$, we conclude $\Dg x=f$ a.e., in the composition sense of Remark 2.2. This ends the proof.
\end{proof}

We give some useful properties of the distributed order fractional integral operator $\Ig$ in Theorems 3.2 and 3.3.

\begin{theorem}
For any $f$ satisfying $\Dg f\in L^1(0,T)$, the following holds.
\begin{equation}
\Ig\,\Dg f(t)=f(t)-f(0),\quad t\in[0,T].
\label{eq:3.4}
\end{equation}
\end{theorem}

\begin{proof}
Since $\Ig\,\Dg f(t)=k_i\ast\left((k_d\ast f)'(t)-k_d(t)f(0)\right)$, we obtain
\begin{equation}
\mathcal{L}[\Ig\,\Dg f(t);s]=\mathcal{L}[k_i\ast(k_d\ast f)'(t)-k_i\ast k_d(t)f(0);s]
\label{eq:3.5}
\end{equation}
Moreover, we have $\mathcal{L}[f'(t);s]=s\mathcal{L}[f(t);s]-f(0)$ and $\mathcal{L}[k_i(t);s]=\frac{1}{B(s)}$ by Property 3.1, therefore
\[
\mathcal{L}(k_d(t);s)=\int_{\gamma_1}^{\gamma_2}\frac{\psi(\alpha)}{\Gamma(1-\alpha)}\mathcal{L}(t^{-\alpha};s)\,d\alpha=\int_{\gamma_1}^{\gamma_2}\frac{\psi(\alpha)}{s^{1-\alpha}}\,d\alpha=\frac{1}{s}B(s).
\]
Accordingly, \eqref{eq:3.5} can be written as
\begin{equation}
\begin{aligned}
\mathcal{L}[\Ig\,\Dg f(t);s]&=\mathcal{L}[k_i\ast(k_d\ast f)'(t);s]-\mathcal{L}[k_i\ast k_d(t)f(0);s]\\
&=\frac{1}{B(s)}\cdot s\mathcal{L}[k_d\ast f(t);s]-\frac{1}{s}f(0)\\
&=\frac{s}{B(s)}\cdot\frac{B(s)}{s}\mathcal{L}[f(t);s]-\frac{1}{s}f(0)\\
&=\mathcal{L}[f(t);s]-\frac{1}{s}f(0)
\end{aligned}
\label{eq:3.6}
\end{equation}
Applying the inverse Laplace transform to both sides of \eqref{eq:3.6}, we have \eqref{eq:3.4}.
\end{proof}

\begin{theorem}
For $\gamma_1>\frac{1}{2}$ and $f\in L^2(0,T;X)$, we have $\Ig f\in C[0,T;X]$.
\end{theorem}

\begin{proof}
Suppose $t_1<t_2$ without loss of generality. Then
\[
\begin{aligned}
\|\Ig u(t_1)-\Ig u(t_2)\|_X
&=\Big\|\int_{0}^{t_1}k_i(t_1-\tau)u(\tau)\,d\tau\\
&\qquad-\int_{0}^{t_2}k_i(t_2-\tau)u(\tau)\,d\tau\Big\|_X\\
&=\Big\|\int_{0}^{t_1}k_i(t_1-\tau)u(\tau)\,d\tau
-\int_{0}^{t_1}k_i(t_2-\tau)u(\tau)\,d\tau\\
&\qquad-\int_{t_1}^{t_2}k_i(t_2-\tau)u(\tau)\,d\tau\Big\|_X\\
&\leq\int_{0}^{t_1}|k_i(t_1-\tau)-k_i(t_2-\tau)|\cdot\|u(\tau)\|_X\,d\tau\\
&\quad+\left\|\int_{t_1}^{t_2}k_i(t_2-\tau)u(\tau)\,d\tau\right\|_X.
\end{aligned}
\]
Also we have
\[
\begin{aligned}
|k_i(t_1-\tau)-k_i(t_2-\tau)|
&=\Big|\tfrac{1}{\pi}\int_{0}^{+\infty}e^{-r(t_1-\tau)}
\tfrac{q(r,\pi)}{p^2(r,\pi)+q^2(r,\pi)}\,dr\\
&\qquad-\tfrac{1}{\pi}\int_{0}^{+\infty}e^{-r(t_2-\tau)}
\tfrac{q(r,\pi)}{p^2(r,\pi)+q^2(r,\pi)}\,dr\Big|\\
&\leq\frac{1}{\pi}\int_{0}^{+\infty}|e^{-r(t_1-\tau)}-e^{-r(t_2-\tau)}|
\frac{1}{q(r,\pi)}\,dr\\
&\leq\frac{\Gamma(1-\gamma_1)}{\pi q(1,\pi)}
|(t_1-\tau)^{\gamma_1-1}-(t_2-\tau)^{\gamma_1-1}|\\
&\quad+\frac{\Gamma(1-\gamma_2)}{\pi q(1,\pi)}
|(t_1-\tau)^{\gamma_2-1}-(t_2-\tau)^{\gamma_2-1}|.
\end{aligned}
\]
Therefore we have
\[
\begin{aligned}
\int_{0}^{t_1}|k_i(t_1-\tau)-k_i(t_2-\tau)|\cdot\|u(\tau)\|_X\,d\tau
&\leq\left(\int_{0}^{t_1}|k_i(t_1-\tau)-k_i(t_2-\tau)|^2\,d\tau\right)^{1/2}\|u\|_{L^2(0,T;X)}\\
&\leq c_1(t_2-t_1)^{\gamma_1-1/2}\|u\|_{L^2(0,T;X)}.
\end{aligned}
\]
and
\[
\begin{aligned}
\left\|\int_{t_1}^{t_2}k_i(t_2-\tau)u(\tau)\,d\tau\right\|_X
&\leq\left(\int_{t_1}^{t_2}k_i^2(t_2-\tau)\,d\tau\right)^{1/2}\|u\|_{L^2(0,T;X)}\\
&\leq c_2(t_2-t_1)^{\gamma_1-1/2}\|u\|_{L^2(0,T;X)}.
\end{aligned}
\]
From the above estimates and $\frac{1}{2}<\gamma_1<\gamma_2<1$, we obtain the conclusion.
\end{proof}

Now, we consider the following initial value problem for a system of distributed order nonlinear FDEs:
\begin{equation}
\Dg g_m(t)+Ag_m(t)+h_m(t,g_m(t))=f_m(t),
\label{eq:3.9}
\end{equation}
\begin{equation}
g_m(0)=u_{0m},
\label{eq:3.10}
\end{equation}
where $u_{0m}\in\mathbf{R}^{m}$, $A\in\mathbf{R}^{m\times m}$ and
\[
\begin{aligned}
h_m(t,g_m(t))=\big(&g_m(t)^{T}A_1g_m(t),\ g_m(t)^{T}A_2g_m(t),\\
&\cdots,\ g_m(t)^{T}A_mg_m(t)\big)^{T},\quad A_i\in\mathbf{R}^{m\times m},\ i=1,2,\cdots,m.
\end{aligned}
\]
This problem arises in the Galerkin approximation of the Navier--Stokes equations in Section 4.

The solution of Problem \eqref{eq:3.9}--\eqref{eq:3.10} is understood in the following sense.

\begin{definition}
Let $f_m\in\{L^2[0,T]\}^{m}$. If $g_m$ satisfying
\[
\Dg g_m\in\{L^2[0,T]\}^{m}
\]
fulfils \eqref{eq:3.9} and \eqref{eq:3.10}, then $g_m$ is called a solution of Problem \eqref{eq:3.9}, \eqref{eq:3.10}.
\end{definition}

\begin{theorem}
Problem \eqref{eq:3.9}, \eqref{eq:3.10} has a local solution.
\end{theorem}

\begin{proof}
Assuming $\|u_{0m}\|_{\infty}<c$ and taking $\hat{T}$ as
\begin{equation}
\hat{T}:=\left(\frac{c\cdot\pi\cdot q(1,\pi)\cdot(2\gamma_1-1)}{8\Gamma^2(1-\gamma_2)\left(M_{f_m}+c\|A\|_{\infty}+4c^2\max_i\|A_i\|_{\infty}\right)}\right)^{1/(2\gamma_1-1)},
\label{eq:3.11}
\end{equation}
we prove the existence of a solution on $[0,\hat{T}]$.

By Theorem 3.1, $g_m(t)$ is a solution of Problem \eqref{eq:3.9}, \eqref{eq:3.10} if and only if it is a solution of the integral equation
\begin{equation}
u(t)=u_{0m}+\int_{0}^{t}k_i(t-\tau)\left(f_m(\tau)-Au(\tau)-h_m(\tau,u(\tau))\right)d\tau
\label{eq:3.12}
\end{equation}
Indeed, if $g_m(t)$ is a solution of Problem \eqref{eq:3.9}, \eqref{eq:3.10} in the sense of Definition 3.1, then it follows from Theorem 3.2 that
\[
g_m(t)=g_m(0)+\Ig\left(f_m(t)-Ag_m(t)-h_m(t,g_m(t))\right).
\]
Conversely, if $g_m\in\{C[0,\hat{T}]\}^{m}$ is a solution of \eqref{eq:3.12}, then \eqref{eq:3.10} holds, and \eqref{eq:3.9} follows from Theorem 3.1.

Let us prove the existence of the solution of \eqref{eq:3.12} on the interval $[0,\hat{T}]$ by Picard iteration. The iterative scheme for \eqref{eq:3.12} is as follows.
\begin{equation}
\begin{aligned}
u_0(t)&=u_{0m},\\
u_{n+1}(t)&=u_{0m}+\int_{0}^{t}k_i(t-\tau)\left(f_m(\tau)-Au_n(\tau)-h_m(\tau,u_n(\tau))\right)d\tau,\quad n=0,1,\cdots,
\end{aligned}
\label{eq:3.13}
\end{equation}
Now using
\[
|h_{im}(t,g_m(t))|\leq\|A_i\|_{\infty}\|g_m(t)\|_{\infty}^{2},\qquad \|h_m(t,g_m(t))\|_{\infty}\leq\max_i\|A_i\|_{\infty}\cdot\|g_m(t)\|_{\infty}^{2},
\]
set $M_{f_m}:=\|f_m\|_{L^2(0,\hat T;\mathbf R^m)}$. Since $\gamma_1>\frac12$, the kernel $k_i$ belongs to $L^2_{\mathrm{loc}}$; by the Cauchy--Schwarz inequality,
\[
\Big\|\int_0^t k_i(t-\tau)f_m(\tau)\,d\tau\Big\|_{\infty}\leq \Big(\int_0^t k_i^2(t-\tau)\,d\tau\Big)^{1/2}M_{f_m}.
\]
Therefore, without loss of generality assuming $\hat{T}<1$, using the kernel upper bound in Property 3.2(i) and the choice \eqref{eq:3.11}, we have
\[
\begin{aligned}
\|u_1(t)\|_{\infty}&\leq\|u_{0m}\|_{\infty}+\Big\|\int_0^t k_i(t-\tau)\big(f_m(\tau)-Au_{0m}-h_m(\tau,u_{0m})\big)\,d\tau\Big\|_{\infty}\\
&\leq c+\Big(\int_0^t k_i^2(t-\tau)\,d\tau\Big)^{1/2}\Big(M_{f_m}+c\|A\|_{\infty}+\max_i\|A_i\|_{\infty}c^2\Big)\\
&\leq 2c.
\end{aligned}
\]
Accordingly, $\|u_1\|_{C[0,\hat{T}]}\leq 2c$.

The interval $\hat T$ in \eqref{eq:3.11} depends explicitly on the initial data, the forcing term and the distributed order parameters: it decreases as $\|u_{0m}\|_{\infty}$, $M_{f_m}$, $\|A\|_{\infty}$ and $\max_i\|A_i\|_{\infty}$ grow, and it depends on $\gamma_1,\gamma_2$ through the factors $\Gamma(1-\gamma_2)$, $2\gamma_1-1$ and $q(1,\pi)$. The assumption $\|u_{0m}\|_{\infty}<c$ fixes the radius $2c$ of the ball in which the Picard iteration is considered.

For any $n\in\mathbf{N}$, assuming that
\[
\|u_1\|_{C[0,\hat{T}]}\leq 2c,\ \|u_2\|_{C[0,\hat{T}]}\leq 2c,\ \cdots,\ \|u_n\|_{C[0,\hat{T}]}\leq 2c,
\]
we prove $\|u_{n+1}\|_{C[0,\hat{T}]}\leq 2c$.

We first evaluate $\|u_{n+1}-u_n\|_{C[0,\hat{T}]}$. From \eqref{eq:3.13}, we obtain
\[
\begin{aligned}
\|u_{n+1}(t)-u_n(t)\|_{\infty}
\leq\int_{0}^{t}|k_i(t-\tau)|\big(&\|A\|_{\infty}\|u_n(\tau)-u_{n-1}(\tau)\|_{\infty}\\
&+\|h_m(\tau,u_n(\tau))-h_m(\tau,u_{n-1}(\tau))\|_{\infty}\big)\,d\tau.
\end{aligned}
\]
On the other hand, using the recursive assumption, since
\[
\begin{aligned}
\|h_m(\tau,u_n(\tau))-h_m(\tau,u_{n-1}(\tau))\|_{\infty}
\leq 4c\max_i\|A_i\|_{\infty}\|u_n(\tau)-u_{n-1}(\tau)\|_{\infty},
\end{aligned}
\]
we have
\[
\|u_{n+1}(t)-u_n(t)\|_{\infty}\leq N\|u_n-u_{n-1}\|_{C[0,\hat{T}]},\quad N<1.
\]
where $N$ is the contraction constant less than 1 by the choice of $\hat{T}$. More explicitly, applying the upper bound for $k_i$ in Property 3.2(i) and the Lipschitz estimate for $h_m$ stated above, the integral of the kernel over $[0,t]$ is bounded by $C(\gamma_1,\gamma_2,\psi)\,t^{\gamma_1}$ (the $\gamma_2$-term is controlled by the same power since $\gamma_2>\gamma_1$). Hence
\[
\begin{aligned}
N\leq C(\gamma_1,\gamma_2,\psi)\bigl(\|A\|_{\infty}+4c\max_i\|A_i\|_{\infty}\bigr)\,\hat T^{\gamma_1},
\end{aligned}
\]
where $C(\gamma_1,\gamma_2,\psi)$ depends only on the weight and the orders. The choice of $\hat T$ in \eqref{eq:3.11} ensures $N<1$, so that the iterative operator maps the ball $B_{2c}(u_{0m})$ into itself and the Picard sequence is a Cauchy sequence in $C[0,\hat T]$.

Thus every term of the Picard iterative sequence belongs to the ball $B_{2c}(u_{0m})$ centered at the initial point, and the sequence is a Cauchy sequence. Therefore, the Picard iteration sequence converges, and its limit is a solution of the integral equation \eqref{eq:3.12}.
\end{proof}

\section{Existence of weak solutions for distributed order\\ time-fractional Navier--Stokes equations}

In this section, we prove the existence of weak solutions for the distributed order time-fractional Navier--Stokes equations by the Galerkin method, using the results of Section 3. Throughout this section, we assume that the spatial dimension is less than $4$. The Galerkin approximation method for time-fractional Navier--Stokes equations was developed in \cite{29}.

The main spaces are as follows.
\[
\begin{aligned}
\mathscr{V}&:=\{u\in(C_0^{\infty}(\Omega))^{n}\mid \mathrm{div}\,u=0\},\\
\mathbf{H}&:=\text{the closure of }\mathscr{V}\text{ in }(L^2(\Omega))^{n},\\
\mathbf{V}&:=\text{the closure of }\mathscr{V}\text{ in }(H_0^1(\Omega))^{n}.
\end{aligned}
\]
$\mathbf{V}$ is a Hilbert space with the scalar product
\[
((u,v))_{H_0^1(\Omega)}=\sum_{i=1}^{n}(D_i u,D_i v)_{L^2(\Omega)}.
\]
Also,
\[
\mathbf{V}\subset\mathbf{H}\equiv\mathbf{H}^{*}\subset\mathbf{V}^{*},
\]
and each space is dense in the next one, and the corresponding embedding is continuous.

\begin{remark}
$\mathbf{V}=\{u\in\{H_0^1(\Omega)\}^{n},\ \mathrm{div}\,u=0\}$, $\mathbf{H}=\{u\in\{L^2(\Omega)\}^{n},\ \mathrm{div}\,u=0,\ \gamma_v u=0\}$.
\end{remark}

First, let us derive a weak formulation for problem \eqref{eq:1.1}--\eqref{eq:1.4}.

Let $u$ and $p$ be classical solutions of problem \eqref{eq:1.1}--\eqref{eq:1.4}, for instance with $u\in C^2(\overline{Q})$ and $p\in C^1(\overline{Q})$, where $\overline{Q}=[0,T]\times\Omega$.

Taking the $\mathbf{L}^2(\Omega)$-scalar product of both sides of \eqref{eq:1.1} with $v\in\mathscr{V}$, we have
\begin{equation}
(\Dg u,\ v)_{L^2(\Omega)}+\nu(-\Delta u,\ v)_{L^2(\Omega)}+((u\cdot\nabla)u,\ v)_{L^2(\Omega)}=(\nabla p,\ v)_{L^2(\Omega)}+(f,\ v)_{L^2(\Omega)}.
\label{eq:4.1}
\end{equation}
Now using the fact that
\[
(-\Delta u,\ v)_{L^2(\Omega)}=((u,\ v))_{H_0^1(\Omega)},\qquad (\nabla p,\ v)_{L^2(\Omega)}=0,
\]
\eqref{eq:4.1} is expressed as follows.
\begin{equation}
(\Dg u,\ v)_{L^2(\Omega)}+\nu((u,\ v))_{H_0^1(\Omega)}+((u\cdot\nabla)u,\ v)_{L^2(\Omega)}=(f,\ v)_{L^2(\Omega)},\quad\forall v\in\mathscr{V}.
\label{eq:4.2}
\end{equation}
In \eqref{eq:4.2}, the term $((u,\ v))_{H_0^1(\Omega)}$ is continuous with respect to $v\in\mathbf{V}$ by the Poincar\'e inequality, and all the remaining terms are continuous with respect to $v\in\mathbf{V}$ in view of $H_0^1(\Omega)$; hence \eqref{eq:4.2} holds in $\mathbf{V}$. That is,
\begin{equation}
(\Dg u,\ v)_{L^2(\Omega)}+\nu((u,\ v))_{H_0^1(\Omega)}+((u\cdot\nabla)u,\ v)_{L^2(\Omega)}=(f,\ v)_{L^2(\Omega)},\quad\forall v\in\mathbf{V}.
\label{eq:4.3}
\end{equation}
Moreover, since the mapping
\[
v\in\mathbf{V}\to((u,\ v))_{H_0^1(\Omega)}\in\mathbf{R}
\]
is bounded and linear in $\mathbf{V}$ for any $u\in\mathbf{V}$, there exists an element $Au\in\mathbf{V}^{*}$ such that
\[
\langle Au,v\rangle=((u,v))_{H_0^1(\Omega)},\quad\forall v\in\mathbf{V}.
\]
Also, since
\[
((u\cdot\nabla)u,\ v)_{L^2(\Omega)}=\sum_{i,j=1}^{n}\int_{\Omega}u_i\cdot(D_i u_j)v_j\,dx
\]
$b$ defined by
\[
b(u,v,w):=\sum_{i,j=1}^{n}\int_{\Omega}u_i\cdot(D_i v_j)w_j\,dx
\]
is trilinear and continuous on $\mathbf{V}\times\mathbf{V}\times\mathbf{V}$ (see \cite[Lemma 1.2, p.~162]{14}). Therefore, $B(u,v)\in\mathbf{V}^{*}$, where
\[
\langle B(u,v),w\rangle:=b(u,v,w),\quad\forall w\in\mathbf{V}.
\]
Writing $B(u):=B(u,u)$, we can express \eqref{eq:4.3} as follows.
\begin{equation}
(\Dg u,\ v)_{L^2(\Omega)}+\nu\langle Au,v\rangle+\langle B(u),v\rangle=(f,\ v)_{L^2(\Omega)},\quad\forall v\in\mathbf{V}.
\label{eq:4.4}
\end{equation}
By Riesz's theorem, since
\[
(\Dg u,\ v)_{L^2(\Omega)}=\langle\Dg u,v\rangle,\quad\forall v\in\mathbf{V},
\]
\[
\langle f,v\rangle=(f,\ v)_{L^2(\Omega)},\quad\forall v\in\mathbf{V},
\]
\eqref{eq:4.4} can be written as follows in view of the fact that $f\in L^2(0,T;\mathbf{V}^{*})$ and $\Dg u\in L^1(0,T;\mathbf{V}^{*})$.
\begin{equation}
\langle\Dg u,v\rangle+\nu\langle Au,v\rangle+\langle B(u),v\rangle=\langle f,v\rangle,\quad\forall v\in\mathbf{V}.
\label{eq:4.5}
\end{equation}
Since $\Omega$ has the smooth boundary, $u(t,\cdot)\in H_0^{1}(\Omega)$ by \eqref{eq:1.3} and $u\in L^2(0,T;\mathbf{V})$ by \eqref{eq:1.2} and Remark 4.1. Moreover, since the operator $A$ is continuous and linear from $\mathbf{V}$ to $\mathbf{V}^{*}$, we have $Au\in L^2(0,T;\mathbf{V}^{*})$. Also, since the spatial dimension is less than $4$ and $u\in L^2(0,T;\mathbf{V})$, we have $B(u)\in L^1(0,T;\mathbf{V}^{*})$ (see \cite[Lemma 3.1, p.~281]{13}). Indeed, the trilinear estimate
\[
|\langle B(u),v\rangle|=|b(u,u,v)|\leq C\|u\|_{L^4(\Omega)}^2\|v\|_{\mathbf V}
\]
holds, and the Sobolev embedding $H_0^1(\Omega)\hookrightarrow L^4(\Omega)$ is continuous precisely for $n<4$, so that $\|u\|_{L^4}\leq C\|u\|_{\mathbf V}$ and $\|B(u)\|_{\mathbf V^*}\leq C\|u\|_{\mathbf V}^2\in L^1(0,T)$ because $u\in L^2(0,T;\mathbf V)$.

\begin{definition}
Assume $\gamma_1>\frac12$. Let $f\in L^2([0,T];\mathbf{V}^{*})$, $u_0\in\mathbf{H}$. A function $u$ satisfying
\begin{equation}
u\in L^2(0,T;\mathbf{V}),\quad \Dg u\in L^1(0,T;\mathbf{V}^{*})
\label{eq:4.6}
\end{equation}
is called a weak solution of problem \eqref{eq:1.1}--\eqref{eq:1.4} if the two following conditions hold, in the senses made precise below:
\begin{equation}
\Dg u+\nu Au+B(u)=f\quad\text{in }\mathcal D'(0,T;\mathbf{V}^{*}),
\label{eq:4.7}
\end{equation}
\begin{equation}
u(0)=u_0\quad\text{in }\mathbf H.
\label{eq:4.8}
\end{equation}
The equation \eqref{eq:4.7} is satisfied in the sense of scalar distributions with respect to the time variable, i.e.\ after testing against every $v\in\mathbf V$, the resulting scalar identity holds in $\mathcal D'(0,T)$. The initial condition \eqref{eq:4.8} is not understood pointwise on the $L^2$-class: under $\gamma_1>\frac12$, Theorem 3.3 and Lemma 4.2 imply that every $u$ in the class \eqref{eq:4.6} possesses a representative in $C([0,T];\mathbf H)$, and \eqref{eq:4.8} means that the trace of this continuous representative at $t=0$ equals $u_0$ in $\mathbf H$.
\end{definition}

\begin{remark}\label{rem:trace}
The regularity assumptions are $f\in L^2(0,T;\mathbf V^*)$ and $u_0\in\mathbf H$. When $\gamma_1>\frac12$, Theorem 3.3 and Lemma 4.2 imply that every $u$ in the above class possesses a representative in $C([0,T];\mathbf H)$; hence the trace $u(0)\in\mathbf H$ is well defined, and the initial condition \eqref{eq:4.8} is understood in this trace sense, while the equation \eqref{eq:4.7} is satisfied in the sense of scalar distributions in time.
\end{remark}

Now we consider the local existence of the Galerkin approximation for \eqref{eq:4.7}--\eqref{eq:4.8}.

Since $\mathbf{V}$ is separable and $\mathscr{V}$ is dense in $\mathbf{V}$, there exists a standard orthogonal system $w_1,\cdots,w_m,\cdots$ in $\mathscr{V}$ which is complete in $\mathbf{V}$.

Let us seek the approximate solution in the following form.
\[
u_m=\sum_{i=1}^{m}g_{im}(t)w_i.
\]
Then we have the following problem.
\begin{equation}
(\Dg u_m(t),\ w_i)+\nu((u_m(t),\ w_i))+b(u_m(t),\ u_m(t),\ w_i)=\langle f(t),w_i\rangle,\quad t\in[0,T],\ i=1,m,
\label{eq:4.9}
\end{equation}
\begin{equation}
u_m(0)=u_{0m},
\label{eq:4.10}
\end{equation}
where $u_{0m}$ is the orthogonal projection of $u_0$ onto $\mathbf{H}_{m}=\mathrm{span}\{w_1,\cdots,w_m\}$.

From \eqref{eq:4.9}, \eqref{eq:4.10}, we obtain the following system of distributed order nonlinear fractional ordinary differential equations with unknowns $g_{im}$.
\begin{equation}
\Dg g_{im}(\tau)+\nu\sum_{j=1}^{m}((w_i,w_j))g_{im}(t)+\sum_{j,k=1}^{m}b(w_j,w_k,w_i)g_{jm}(t)g_{km}(t)=(f(t),w_i),
\label{eq:4.11}
\end{equation}
\begin{equation}
g_{im}(0)=\text{the }i\text{-th component of }u_{0m}.
\label{eq:4.12}
\end{equation}
The local existence of a solution of Problem \eqref{eq:4.11}--\eqref{eq:4.12} is guaranteed by Theorem 3.4.

By the standard continuation principle, this local solution extends to the whole interval $[0,T]$. Indeed, the a priori estimates obtained below in Lemma 4.5 hold on any interval $[0,\tau]$ contained in $[0,T]$ on which the solution exists, with constants independent of $\tau$; consequently, finite-time blow-up is excluded. Hence the Galerkin approximate solution exists on the whole interval $[0,T]$, and the estimates of Lemma 4.5 are legitimate there.

We now discuss the global existence and boundedness of the Galerkin approximate solution.

To this end, we will prove some lemmas.

\begin{lemma}
Let $X$ be a real Hilbert space (with scalar product denoted by $(\cdot,\cdot)_X$ and norm by $\|\cdot\|_X$), and let $v:[0,T]\to X$ be absolutely continuous. Then,
\begin{equation}
(v(t),\ \Dgt v(t))_X\geq\frac{1}{2}\Dgt\|v(t)\|_X^{2},
\label{eq:4.13}
\end{equation}
where $\Dgt$ is the non-regularized Caputo distributed order fractional derivative of Definition 2.5.
\end{lemma}

\begin{proof}
The left-hand side of \eqref{eq:4.13} is expressed by
\[
(v(t),\ \Dgt v(t))_X=\int_{\gamma_1}^{\gamma_2}\psi(\alpha)\frac{1}{\Gamma(1-\alpha)}\int_{0}^{t}\frac{1}{(t-\tau)^{\alpha}}(v(t),\ v'(\tau))_X\,d\tau\,d\alpha,
\]
and the right-hand side of \eqref{eq:4.13} is expressed by
\[
\frac{1}{2}\Dgt\|v(t)\|_X^{2}=\int_{\gamma_1}^{\gamma_2}\psi(\alpha)\frac{1}{\Gamma(1-\alpha)}\int_{0}^{t}\frac{1}{(t-\tau)^{\alpha}}(v(\tau),\ v'(\tau))_X\,d\tau\,d\alpha.
\]
Therefore, from the above two expressions, \eqref{eq:4.13} is equivalent to the following expression.
\[
\int_{\gamma_1}^{\gamma_2}\psi(\alpha)\frac{1}{\Gamma(1-\alpha)}\int_{0}^{t}\frac{1}{(t-\tau)^{\alpha}}(v(t)-v(\tau),\ v'(\tau))_X\,d\tau\,d\alpha\geq 0
\]
Taking $y(\tau):=v(t)-v(\tau)$, we have $y'(\tau)=-v'(\tau)$. So, we have
\[
\frac{1}{2}\int_{\gamma_1}^{\gamma_2}\psi(\alpha)\frac{1}{\Gamma(1-\alpha)}\int_{0}^{t}\frac{1}{(t-\tau)^{\alpha}}\left(\|y(\tau)\|_X^{2}\right)'d\tau\,d\alpha\leq 0.
\]
Now we evaluate the integral using integration by parts. We have
\[
\int_{0}^{t}\frac{1}{(t-\tau)^{\alpha}}\left(\|y(\tau)\|_X^{2}\right)'d\tau=-\frac{1}{t^{\alpha}}\|y(0)\|_X^{2}-\alpha\int_{0}^{t}\frac{1}{(t-\tau)^{\alpha+1}}\|y(\tau)\|_X^{2}\,d\tau\leq 0.
\]
Considering the fact that $\psi(\alpha)\geq 0$, the assertion holds.
\end{proof}

\begin{lemma}
Let $v:[0,T]\to X$ be an abstract function satisfying $\Dg v\in L^2(0,T;X)$. If $\gamma_1>\frac{1}{2}$, then
\begin{equation}
\Dg\left(v(t),\Dg v(t)\right)_X\geq\frac{1}{2}\left(\|v(t)\|_X^{2}-\|v(0)\|_X^{2}\right).
\label{eq:4.19}
\end{equation}
\end{lemma}

\begin{proof}
For any $u\in C^1([0,T],X)$, we have $u\in L^2(0,T;X)$, and $\Dg v\in L^2(0,T;X)$ by assumption.

Denote by $\mathbf{H}^{\psi,(\gamma_1,\gamma_2)}$ the completion of $C^1([0,T],X)$ with respect to the norm
\[
\|f\|_{L^2(0,T;X)}+\|\Dg f\|_{L^2(0,T;X)}.
\]
For $u\in\mathbf{H}^{\psi,(\gamma_1,\gamma_2)}$, we have $\Dg u\in L^2(0,T;X)$. Denoting $\Dg u(t)$ by $\varphi(t)$, it follows from Theorem 3.2 that
\[
u(t)=u(0)+\Ig\varphi(t).
\]
Consequently, since $\gamma_1>\frac{1}{2}$, Theorem 3.3 yields $u\in C([0,T],X)$. Thus, we have
\[
C^1([0,T],X)\subset\mathbf{H}^{\psi,(\gamma_1,\gamma_2)}\subset C([0,T],X).
\]
Therefore, for any $u\in\mathbf{H}^{\psi,(\gamma_1,\gamma_2)}$, there exists a sequence $\{u_n\}\subset C^1([0,T],X)$ such that
\[
\|u_n-u\|_{\mathbf{H}^{\psi,(\gamma_1,\gamma_2)}}\to 0,\quad n\to\infty,
\]
\[
\|u_n-u\|_{C([0,T],X)}\to 0,\quad n\to\infty.
\]
It follows from the result proved above that
\[
(u_n(t),\ \Dgt u_n(t))_X\geq\frac{1}{2}\Dgt\|u_n(t)\|_X^{2}.
\]
Since $\{u_n\}\subset C^1([0,T],X)$, we have $\Dgt u_n(t)=\Dg u_n(t)$, and therefore,
\[
(u_n(t),\ \Dg u_n(t))_X\geq\frac{1}{2}\Dg\|u_n(t)\|_X^{2}.
\]
Applying $\Ig$ to both sides of the above expression, it follows from Theorem 3.2 that
\[
\Ig\left(u_n(t),\ \Dg u_n(t)\right)_X\geq\frac{1}{2}\left(\|u_n(t)\|_X^{2}-\|u_n(0)\|_X^{2}\right)
\]
and from the convergence, we obtain
\[
\frac{1}{2}\left(\|u_n(t)\|_X^{2}-\|u_n(0)\|_X^{2}\right)\to\frac{1}{2}\left(\|u(t)\|_X^{2}-\|u(0)\|_X^{2}\right).
\]
Now we evaluate the difference
\[
\left|\Ig\left(u_n(t),\ \Dg u_n(t)\right)_X-\Ig\left(u(t),\ \Dg u(t)\right)_X\right|.
\]
We have
\[
\begin{aligned}
&\left|\Ig\left(u_n(t),\ \Dg u_n(t)\right)_X-\Ig\left(u_n(t),\ \Dg u(t)\right)_X\right|\\
&\quad\leq\|u_n\|_{C(0,T;X)}
\left(\int_{0}^{t}k_i^2(t-\tau)\,d\tau\right)^{1/2}
\|\Dg u_n-\Dg u\|_{L^2(0,T;X)},
\end{aligned}
\]
and
\[
\begin{aligned}
&\left|\Ig\left(u_n(t),\ \Dg u(t)\right)_X-\Ig\left(u(t),\ \Dg u(t)\right)_X\right|\\
&\quad\leq\|u_n-u\|_{C(0,T;X)}
\left(\int_{0}^{t}k_i^2(t-\tau)\,d\tau\right)^{1/2}
\|\Dg u\|_{L^2(0,T;X)}.
\end{aligned}
\]
Therefore, by the above estimates, the assertion holds.
\end{proof}

For convenience, we introduce the following notation.
\[
B_{\eta_1}^{\eta_2}:=\int_{\gamma_1}^{\gamma_2}\psi(\alpha)(2\pi)^{\alpha}\,d\alpha,\qquad \hat{B}_{\eta_1}^{\eta_2}(\tau):=\int_{\eta_1}^{\eta_2}\psi(\alpha)(2i\pi\tau)^{\alpha}\,d\alpha,\quad \tau\in\mathbf{R}.
\]

\begin{lemma}
For $\gamma^{*}\in(\gamma_1,\gamma_2)$, if $B_{\gamma^{*}}^{\gamma_2}\neq 0$, then the following holds.
\[
\left|\hat{B}_{\gamma^{*}}^{\gamma_2}(\tau)\right|\geq c_2\cdot|\tau|^{\gamma^{*}},\quad |\tau|>1,
\]
where $c_2=B_{\gamma^{*}}^{\gamma_2}\cdot\sin\frac{\gamma^{*}\pi}{2}$.
\end{lemma}

\begin{proof}
Since $\left|\hat{B}_{\gamma^{*}}^{\gamma_2}(\tau)\right|=\left|\int_{\gamma^{*}}^{\gamma_2}\psi(\alpha)(2\pi|\tau|)^{\alpha}e^{\pm\alpha\pi i/2}\,d\alpha\right|$, we have
\[
\left|\hat{B}_{\gamma^{*}}^{\gamma_2}(\tau)\right|\geq\int_{\gamma^{*}}^{\gamma_2}\psi(\alpha)(2\pi|\tau|)^{\alpha}\sin\frac{\alpha\pi}{2}\,d\alpha\geq B_{\gamma^{*}}^{\gamma_2}\cdot|\tau|^{\gamma^{*}}\cdot\sin\frac{\gamma^{*}\pi}{2}.
\]
\end{proof}

\begin{lemma}
For $\gamma_2>\gamma^{*}\geq\gamma_3$, $\eta_2>\eta_1$, $\gamma_3-2\eta_2>\gamma_4$, the following holds.
\begin{equation}
\exists\,c_3>0;\quad \left|\hat{B}_{\eta_1}^{\eta_2}(\tau)\right|^2\leq c_3\cdot\frac{1+\left|\hat{B}_{\gamma^{*}}^{\gamma_2}(\tau)\right|}{1+\left|\hat{B}_{\gamma_4}^{\gamma_3-2\eta_2}(\tau)\right|},\quad \tau\in\mathbf{R}.
\label{eq:4.25}
\end{equation}
\end{lemma}

\begin{proof}
Inequality \eqref{eq:4.25} can be equivalently expressed as
\[
\frac{\left|\hat{B}_{\eta_1}^{\eta_2}(\tau)\right|^2+\left|\hat{B}_{\eta_1}^{\eta_2}(\tau)\right|^2\cdot\left|\hat{B}_{\gamma_4}^{\gamma_3-2\eta_2}(\tau)\right|}{1+\left|\hat{B}_{\gamma^{*}}^{\gamma_2}(\tau)\right|}\leq c_3,\quad \tau\in\mathbf{R}.
\]
It follows from the continuity of $\hat{B}_{\lambda_1}^{\lambda_2}(\tau)$ for $\lambda_1,\lambda_2\in(0,1)$ that the left-hand side is bounded for $|\tau|\leq 1$.

If $|\tau|>1$, then we can easily obtain
\[
\left|\hat{B}_{\lambda_1}^{\lambda_2}(\tau)\right|\leq\sqrt{2}B_{\lambda_1}^{\lambda_2}\cdot|\tau|^{\lambda_2}.
\]
So we have
\[
\frac{\left|\hat{B}_{\eta_1}^{\eta_2}(\tau)\right|+\left|\hat{B}_{\eta_1}^{\eta_2}(\tau)\right|\cdot\left|\hat{B}_{\gamma_4}^{\gamma_3-2\eta_2}(\tau)\right|}{1+\left|\hat{B}_{\gamma^{*}}^{\gamma_2}(\tau)\right|}\leq\frac{\sqrt{2}B_{\eta_1}^{\eta_2}\cdot|\tau|^{\eta_2}+2B_{\eta_1}^{\eta_2}\cdot B_{\gamma_4}^{\gamma_3-2\eta_2}\cdot|\tau|^{\gamma_3}}{1+B_{\gamma^{*}}^{\gamma_2}\cdot\sin\frac{\gamma^{*}\pi}{2}\cdot|\tau|^{\gamma^{*}}}.
\]
Therefore, by Lemma 4.3, the right-hand side is bounded for $|\tau|>1$. Considering the boundedness for $|\tau|\leq 1$, this ends the proof.
\end{proof}

$F$ is the Fourier transform defined as
\[
F(v)(\tau)=\int_{-\infty}^{+\infty}e^{-2i\pi t\tau}v(t)\,dt.
\]

Let $X_0,X_1,X$ be Hilbert spaces satisfying $X_0\subset X\subset X_1$, where every embedding is continuous and, in particular, the embedding of $X_0$ into $X$ is compact.

\begin{definition}
For any $\mu_1,\mu_2\in(0,1)$, $\mu_1<\mu_2$, the distributed order fractional derivative of $v\in L^2(\mathbb{R},X_1)$ is defined by
\[
{}_{-\infty}\mathbf{D}_{t}^{\psi,(\mu_1,\mu_2)}v(t):=\frac{d}{dt}\int_{-\infty}^{t}k_d(t-s)v(s)\,ds.
\]
\end{definition}

Obviously, we have $F\left({}_{-\infty}\mathbf{D}_{t}^{\psi,(\mu_1,\mu_2)}v(t);\tau\right)=\left(\hat{B}_{\mu_1}^{\mu_2}(\tau)\hat{v}(\tau)\right)$.

Let us introduce the scalar product and norm in the function space
\[
\mathbf{W}^{\psi,(\mu_1,\mu_2)}(\mathbb{R},X_0,X_1):=\{v\in L^2(\mathbb{R},X_0):\ {}_{-\infty}\mathbf{D}_{t}^{\psi,(\mu_1,\mu_2)}v\in L^2(\mathbb{R},X_1)\}
\]
as
\[
(v,u)_{\mathbf{W}^{\psi,(\mu_1,\mu_2)}}:=(v,u)_{L^2(\mathbb{R},X_0)}+({}_{-\infty}\mathbf{D}_{t}^{\psi,(\mu_1,\mu_2)}v,\ {}_{-\infty}\mathbf{D}_{t}^{\psi,(\mu_1,\mu_2)}u)_{L^2(\mathbb{R},X_1)},
\]
\[
\|v\|_{\mathbf{W}^{\psi,(\mu_1,\mu_2)}}:=\left\{\|v\|_{L^2(\mathbb{R},X_0)}^{2}+\|\hat{B}_{\mu_1}^{\mu_2}(\cdot)\hat{v}(\cdot)\|_{L^2(\mathbb{R},X_1)}^{2}\right\}^{1/2}.
\]
Then, this space is a Hilbert space.

\begin{theorem}
For any $\mu_1,\mu_2\in(0,1)$, $\mu_1<\mu_2$, $\mathbf{W}^{\psi,(\mu_1,\mu_2)}(\mathbb{R},X_0,X_1)$ is a Hilbert space.
\end{theorem}

\begin{proof}
First, we show that $\|v\|_{\mathbf{W}^{\psi,(\mu_1,\mu_2)}}$ is the norm in $\mathbf{W}^{\psi,(\mu_1,\mu_2)}(\mathbb{R},X_0,X_1)$.

For any $v\in L^2(\mathbb{R},X_0)$, $\|v\|_{\mathbf{W}^{\psi,(\mu_1,\mu_2)}}\geq 0$ and if $\|v\|_{\mathbf{W}^{\psi,(\mu_1,\mu_2)}}=0$, then
\[
\|v\|_{L^2(\mathbb{R},X_0)}=0,\quad \|\hat{B}_{\mu_1}^{\mu_2}\cdot\hat{v}\|_{L^2(\mathbb{R},X_1)}=0,
\]
so we have $v=0$, $\hat{B}_{\mu_1}^{\mu_2}\cdot\hat{v}=0$.

On the other hand, since
\[
\|{}_{-\infty}\mathbf{D}_{t}^{\psi,(\mu_1,\mu_2)}v\|_{L^2(\mathbb{R},X_1)}=\|F({}_{-\infty}\mathbf{D}_{t}^{\psi,(\mu_1,\mu_2)}v)\|_{L^2(\mathbb{R},X_1)}=\|\hat{B}_{\mu_1}^{\mu_2}\hat{v}\|_{L^2(\mathbb{R},X_1)}
\]
by Plancherel's theorem, we get ${}_{-\infty}\mathbf{D}_{t}^{\psi,(\mu_1,\mu_2)}v=0$, since $\hat{B}_{\mu_1}^{\mu_2}\cdot\hat{v}=0$.

The homogeneity and triangle inequality are clear.

Also $\mathbf{W}^{\psi,(\mu_1,\mu_2)}(\mathbb{R},X_0,X_1)$ is obviously a scalar product space.

Now we prove the completeness of $\mathbf{W}^{\psi,(\mu_1,\mu_2)}(\mathbb{R},X_0,X_1)$.

If $\{u_n\}\subset\mathbf{W}^{\psi,(\mu_1,\mu_2)}(\mathbb{R},X_0,X_1)$ is a Cauchy sequence in $L^2(\mathbb{R},X_0)$, then by the completeness of $L^2(\mathbb{R},X_0)$ and $L^2(\mathbb{R},X_1)$, we have
\[
\exists\,u\in L^2(\mathbb{R},X_0);\quad u_n\xrightarrow{L^2(\mathbb{R},X_0)}u\ (n\to\infty),
\]
\[
\exists\,v\in L^2(\mathbb{R},X_1);\quad \hat{B}_{\mu_1}^{\mu_2}\cdot\hat{u}_n\xrightarrow{L^2(\mathbb{R},X_1)}v\ (n\to\infty).
\]
$\hat{B}_{\mu_1}^{\mu_2}\cdot\hat{u}_n$ is given in the sense of Schwartz distributions as follows.
\[
\forall\,\psi\in S(\mathbb{R}),\quad \langle\hat{B}_{\mu_1}^{\mu_2}\cdot\hat{u}_n,\psi\rangle=\langle u_n,F(\hat{B}_{\mu_1}^{\mu_2}\cdot\psi)\rangle.
\]
Therefore, by the continuity,
\[
\langle v,\psi\rangle=\langle u,F(\hat{B}_{\mu_1}^{\mu_2}\cdot\psi)\rangle.
\]
That is, in the sense of Schwartz distributions,
\[
\hat{B}_{\mu_1}^{\mu_2}\cdot\hat{u}=v\in L^2(\mathbb{R},X_1).
\]
Consequently, $\mathbf{W}^{\psi,(\mu_1,\mu_2)}(\mathbb{R},X_0,X_1)$ is complete.

Now, for any bounded set $K\subset\mathbb{R}$, we introduce the function space
\[
\mathbf{W}_{K}^{\psi,(\mu_1,\mu_2)}(\mathbb{R},X_0,X_1):=\{v\in\mathbf{W}^{\psi,(\mu_1,\mu_2)}(\mathbb{R},X_0,X_1):\ \mathrm{supp}\,v\subset K\}.
\]
\end{proof}

\begin{theorem}
For any bounded set $K\subset\mathbb{R}$ and $0<\mu_1<\mu_2<1$, the embedding of $\mathbf{W}_{K}^{\psi,(\mu_1,\mu_2)}(\mathbb{R},X_0,X_1)$ into $L^2(\mathbb{R},X)$ is compact.
\end{theorem}

\begin{proof}
Let $\{u_m\}$ be a bounded sequence in $\mathbf{W}_{K}^{\psi,(\mu_1,\mu_2)}(\mathbb{R},X_0,X_1)$. Since, by Theorem 4.1, $\mathbf{W}^{\psi,(\mu_1,\mu_2)}(\mathbb{R},X_0,X_1)$ is a Hilbert space,
\[
\exists\,u\in\mathbf{W}^{\psi,(\mu_1,\mu_2)}(\mathbb{R},X_0,X_1);\quad u_m\to u\text{ weakly}.
\]
On the other hand, since $\mathbf{W}_{K}^{\psi,(\mu_1,\mu_2)}(\mathbb{R},X_0,X_1)$ is a subspace of $\mathbf{W}^{\psi,(\mu_1,\mu_2)}(\mathbb{R},X_0,X_1)$,
\[
u\in\mathbf{W}_{K}^{\psi,(\mu_1,\mu_2)}(\mathbb{R},X_0,X_1).
\]
Thus $\{u_m\}$ can be regarded as a weakly convergent sequence in $\mathbf{W}_{K}^{\psi,(\mu_1,\mu_2)}(\mathbb{R},X_0,X_1)$. Therefore, it is sufficient to prove that
\[
v_m\xrightarrow{L^2(\mathbb{R},X)}0\text{ strongly},
\]
where $v_m:=u_m-u$.

By the definition of the space $\mathbf{W}_{K}^{\psi,(\mu_1,\mu_2)}(\mathbb{R},X_0,X_1)$,
\[
v_m\xrightarrow{L^2(\mathbb{R},X_0)}0\text{ weakly},\qquad
\hat{B}_{\mu_1}^{\mu_2}\cdot\hat{v}_m\xrightarrow{L^2(\mathbb{R},X_1)}0\text{ weakly}.
\]
For any $\mu>0$, there exists a constant $c_{\mu}$ depending on $\mu$ such that
\[
\|v_m\|_{L^2(\mathbb{R},X)}\leq\mu\|v_m\|_{L^2(\mathbb{R},X_0)}+c_{\mu}\|v_m\|_{L^2(\mathbb{R},X_1)}.
\]
Finally, since $\mu$ is arbitrary in $(0,+\infty)$, if we verify $\|v_m\|_{L^2(\mathbb{R},X_1)}\to 0$, then the strong convergence is proved.

Now, we verify that $\|v_m\|_{L^2(\mathbb{R},X_1)}\to 0$. From Parseval's equality, we have
\[
I_m:=\int_{-\infty}^{+\infty}\|v_m(t)\|_{X_1}^{2}\,dt=\int_{-\infty}^{+\infty}\|\hat{v}_m(\tau)\|_{X_1}^{2}\,d\tau,
\]
so that it follows from the boundedness of the sequence $v_m$ in $\mathbf{W}_{K}^{\psi,(\mu_1,\mu_2)}$ that there exists a constant $c_5$ such that
\[
I_m=\int_{|\tau|\leq M}\|\hat{v}_m(\tau)\|_{X_1}^{2}\,d\tau+\int_{|\tau|>M}\left(1+\left|\hat{B}_{\mu_1}^{\mu_2}(\tau)\right|^2\right)\|\hat{v}_m(\tau)\|_{X_1}^{2}\cdot\frac{1}{\left(1+\left|\hat{B}_{\mu_1}^{\mu_2}(\tau)\right|^2\right)}\,d\tau
\]
\[
\leq\int_{|\tau|\leq M}\|\hat{v}_m(\tau)\|_{X_1}^{2}\,d\tau+\frac{c_5}{\min\limits_{|\tau|>M}\left(1+\left|\hat{B}_{\mu_1}^{\mu_2}(\tau)\right|^2\right)}.
\]
Let us evaluate the second term of the above expression. By Lemma 4.3,
\[
\frac{c_5}{\min\limits_{|\tau|>M}\left(1+c_2^{2}|\tau|^{2\mu_1}\right)}\leq\frac{c_5}{1+c_2^{2}M^{2\mu_1}}.
\]
Hence, for any $\varepsilon>0$, selecting $M>0$ satisfying
\[
\frac{c_5}{1+c_2^{2}M^{2\mu_1}}\leq\frac{\varepsilon}{2},
\]
we get
\[
I_m\leq\int_{|\tau|\leq M}\|\hat{v}_m(\tau)\|_{X_1}^{2}\,d\tau+\frac{\varepsilon}{2}.
\]
For this fixed $M$, proving that
\[
J_m=\int_{|\tau|\leq M}\|\hat{v}_m(\tau)\|_{X_1}^{2}\,d\tau\to 0,\quad m\to+\infty
\]
completes the proof of the theorem.

Now, let $\chi$ be the characteristic function of $K$. Then, since $\mathrm{supp}\,v_m(t)\subset K$, we obtain
\[
\hat{v}_m(\tau)=\int_{-\infty}^{+\infty}e^{-2i\pi t\tau}\chi(t)v_m(t)\,dt.
\]
Therefore,
\[
\|\hat{v}_m(\tau)\|_{X_1}\leq\|v_m\|_{L^2(\mathbf{R};X_1)}\|e^{-2i\pi t\tau}\chi\|_{L^2(\mathbf{R})},
\]
consequently,
\[
\|\hat{v}_m(\tau)\|_{X_1}\leq const.
\]
Denoting the scalar product in $X_0$ by $((\cdot,\cdot))_{X_0}$, for any $\sigma\in X_0$,
\[
((\hat{v}_m(\tau),\sigma))_{X_0}=\int_{-\infty}^{+\infty}((v_m(t),e^{-2i\pi t\tau}\chi(t)\sigma))_{X_0}\,dt,
\]
and therefore, $\hat{v}_m(\tau)$ converges to $0$ weakly in $X_0$ by the weak convergence of $v_m$. Since the embedding of $X_0$ into $X$ is compact, $\hat{v}_m(\tau)$ converges strongly in $X$. Therefore, it converges strongly in $X_1$. Thus the strong convergence is proved.
\end{proof}

\begin{lemma}
For the solution of the initial value problem \eqref{eq:4.11}--\eqref{eq:4.12}, the following hold.
\begin{enumerate}
\item[(\textit{i})] Sequence $\{u_m\}$ is bounded in $L^{\infty}(0,T;\mathbf{H})$.
\item[(\textit{ii})] The sequence $\{u_m\}$ is bounded in $L^2(0,T;\mathbf{V})$.
\end{enumerate}
\end{lemma}

\begin{proof}
First, we prove (i).

Multiplying both sides of \eqref{eq:4.9} by $g_{jm}(t)$ and summing over all $j=\overline{1,m}$, we have
\begin{equation}
(\Dg u_m(t),u_m(t))+\nu\|u_m(t)\|^{2}+b(u_m(t),u_m(t),u_m(t))=\langle f(t),u_m(t)\rangle.
\label{eq:4.31}
\end{equation}
Moreover, from the fact that
\[
b(u_m(t),u_m(t),u_m(t))=\sum_{i,j=1}^{m}\int_{\Omega}u_{mi}\cdot(D_i u_{mj})u_{mj}\,dx=-\frac{1}{2}\sum_{j=1}^{m}\int_{\Omega}\mathrm{div}\,u_m\cdot u_{mj}(t)\,dx=0,
\]
\eqref{eq:4.31} can be expressed as
\[
(\Dg u_m(t),u_m(t))+\nu\|u_m(t)\|^{2}=\langle f(t),u_m(t)\rangle.
\]
Applying the distributed order integral operator $\Ig$ and using Lemma 4.2, we have
\[
|u_m(t)|^{2}+\nu\,\Ig\|u_m(t)\|^{2}\leq|u_m(0)|^{2}+\frac{1}{\nu}\,\Ig\|f(t)\|_{\mathbf{V}^{*}}^{2}.
\]
Thus, there exists a constant $M$ such that
\[
\sup_{t\in[0,T]}|u_m(t)|^{2}\leq M.
\]
Next, we prove (ii). Since
\[
\nu\,\Ig\|u_m(t)\|^{2}\leq|u_m(0)|^{2}+\frac{1}{\nu}\,\Ig\|f(t)\|_{\mathbf{V}^{*}}^{2}
\]
we obtain
\[
\nu\,\IgT\|u_m(t)\|^{2}\leq|u_m(0)|^{2}+\frac{1}{\nu}\,\IgT\|f(t)\|_{\mathbf{V}^{*}}^{2}.
\]
By (ii) of Property 3.2, we get
\[
\IgT\|u_m(t)\|^{2}=\int_{0}^{T}k_i(T-\tau)\|u_m(\tau)\|^{2}\,d\tau\geq\frac{\rho\cdot e^{-T}}{\gamma_2-2\gamma_1+1}\int_{0}^{T}\|u_m(\tau)\|^{2}\,d\tau.
\]
Therefore, we can conclude that
\[
\frac{\rho\cdot e^{-T}}{\gamma_2-2\gamma_1+1}\int_{0}^{T}\|u_m(\tau)\|^{2}\,d\tau\leq|u_m(0)|^{2}+\frac{1}{\nu}\,\IgT\|f(t)\|_{\mathbf{V}^{*}}^{2}.
\]
Hence, $\{u_m\}$ is bounded in $L^2(0,T;\mathbf{V})$.
\end{proof}

Let $\tilde{u}_m$ and $\tilde{k}_d$ be the zero extensions of $u_m$ and $k_d$ to $\mathbf{R}$, respectively, and let $\hat{\tilde{u}}_m$ be the Fourier transform of $\tilde{u}_m$.

\begin{theorem}
Under the assumptions of Lemma 4.4 with $\gamma_4>\frac{1}{2}$, the sequence $\{u_m\}$ is compact in $L^2(0,T;\mathbf{H})$.
\end{theorem}

\begin{proof}
First, we prove $\{\tilde{u}_m\}\subset\mathbf{W}_{[0,T]}^{\psi,(\eta_1,\eta_2)}(\mathbf{R},\mathbf{V},\mathbf{H})$. To this end, it is sufficient to prove that
\[
\int_{-\infty}^{+\infty}|\hat{B}_{\eta_1}^{\eta_2}(\tau)|^{2}\cdot|\hat{\tilde{u}}_m(\tau)|^{2}\,d\tau\leq const.
\]
We introduce the following notation.
\[
G_m(t):=\int_{-\infty}^{t}k_d(t-s)\tilde{u}_m(s)\,ds,\quad t\in[0,+\infty),\qquad d_m(t)=\frac{d}{dt}G_m(t)-k_d(t)u_m(0),\quad t\in[0,T],
\]
\[
d(t):=\int_{0}^{T}k_d'(t-s)u_m(s)\,ds,\quad t\in[0,T],
\]
and denote the zero extension of $d_m$, $d$ to $\mathbf{R}$ by $\tilde{d}_m$, $\tilde{d}$.

$G_m(t)$ has two points of discontinuity, $0$ and $T$. Thus the generalized derivative $\tilde{G}_m(t)$ of $G_m(t)$ is calculated as follows.

For $\varphi\in C_0^{\infty}(\mathbf{R})$, we have
\[
({}_{-\infty}\mathbf{D}_{t}^{\psi,(\gamma_1,\gamma_2)}\tilde{u}_m(t),\varphi)=-\left(\frac{d}{dt}G_m(t),\varphi\right)=-\int_{-\infty}^{+\infty}G_m(t)\frac{d}{dt}\varphi(t)\,dt
\]
\[
=-\varphi(T)G_m(T)+(\tilde{d}_m(t),\varphi(t))+u_m(0)(\tilde{k}_d(t),\varphi(t)).
\]
Hence,
\begin{equation}
{}_{-\infty}\mathbf{D}_{t}^{\psi,(\gamma_1,\gamma_2)}\tilde{u}_m(t)=\tilde{d}_m(t)+u_m(0)\tilde{k}_d(t)+\tilde{d}(t).
\label{eq:4.33}
\end{equation}
Applying the Fourier transform to both sides of \eqref{eq:4.33}, we obtain
\begin{equation}
\hat{B}_{\gamma_1}^{\gamma_2}(\tau)\cdot\hat{\tilde{u}}_m(\tau)=\hat{\tilde{d}}_m(\tau)+u_m(0)\hat{\tilde{k}}_d(\tau)+\hat{\tilde{d}}(\tau),
\label{eq:4.34}
\end{equation}
where $\hat{\tilde{d}}_m$, $\hat{\tilde{k}}_d$, $\hat{\tilde{d}}$ are the Fourier transforms of $\tilde{d}_m$, $\tilde{k}_d$, $\tilde{d}$ respectively.

Therefore we obtain
\begin{equation}
\hat{B}_{\gamma_1}^{\gamma_2}(\tau)\,|\hat{\tilde{u}}_m|^{2}=\langle\hat{\tilde{d}}_m,\hat{\tilde{u}}_m\rangle+(u_m(0),\hat{\tilde{u}}_m)\,\hat{\tilde{k}}_d(\tau)+(\hat{\tilde{d}},\hat{\tilde{u}}_m).
\label{eq:4.35}
\end{equation}
Moreover, by the boundedness of the sequence $u_m$ in $L^2(0,T;\mathbf{V})$ and the relation
\[
d_m=f-\nu Au_m-Bu_m,
\]
we get
\[
\int_{0}^{T}\|d_m(t)\|_{\mathbf{V}^{*}}\,dt\leq\int_{0}^{T}\left(\|f(t)\|_{\mathbf{V}^{*}}+\nu\|u_m(t)\|+c\|u_m(t)\|^{2}\right)dt,
\]
Namely, $d_m\in L^1(0,T;\mathbf{V}^{*})$ and $\tilde{d}_m\in L^1(\mathbf{R};\mathbf{V}^{*})$. By the relation
\[
\|\hat{\tilde{d}}_m(\tau)\|_{\mathbf{V}^{*}}\leq\int_{-\infty}^{+\infty}\|e^{-2\pi i t\tau}\tilde{d}_m(t)\|_{\mathbf{V}^{*}}\,dt=\int_{-\infty}^{+\infty}\|\tilde{d}_m(t)\|_{\mathbf{V}^{*}}\,dt,
\]
we obtain
\[
\mathop{\mathrm{Sup}}\limits_{\tau\in\mathbf{R}}\|\hat{\tilde{d}}_m(\tau)\|_{\mathbf{V}^{*}}\leq C.
\]
Also, by (ii) of Lemma 4.5,
\[
|u_m(0)|\leq const,\quad\forall m.
\]
So, by the Poincar\'e inequality and the above estimates,
\[
|\hat{B}_{\gamma_1}^{\gamma_2}(\tau)|\cdot|\hat{\tilde{u}}_m|^{2}\leq\bar{c}\|\hat{\tilde{u}}_m(\tau)\|.
\]
We evaluate $\int_{-\infty}^{+\infty}|\hat{B}_{\eta_1}^{\eta_2}(\tau)|^{2}|\hat{\tilde{u}}_m(\tau)|^{2}\,d\tau$ under the assumptions of Lemma 4.4 with $\gamma_4>\frac{1}{2}$. From Lemma 4.4 and the above estimate, we get
\[
\begin{aligned}
\int_{-\infty}^{+\infty}|\hat{B}_{\eta_1}^{\eta_2}(\tau)|^{2}|\hat{\tilde{u}}_m(\tau)|^{2}\,d\tau
&\leq c_3\int_{-\infty}^{+\infty}\frac{1+|\hat{B}_{\gamma_1}^{\gamma_2}(\tau)|}{1+|\hat{B}_{\gamma_4}^{\gamma_3-2\eta_2}(\tau)|}|\hat{\tilde{u}}_m(\tau)|^{2}\,d\tau\\
&\leq c_3\int_{-\infty}^{+\infty}\|\hat{\tilde{u}}_m(\tau)\|_{\mathbf{V}}^{2}\,d\tau+c_6\int_{-\infty}^{+\infty}\frac{1}{1+\left|\hat{B}_{\gamma_4}^{\gamma_3-2\eta_2}(\tau)\right|}\|\hat{\tilde{u}}_m(\tau)\|_{\mathbf{V}}\,d\tau.
\end{aligned}
\]
From (ii) of Lemma 4.5 and Parseval's equality, we have $\int_{-\infty}^{+\infty}\|\hat{\tilde{u}}_m(\tau)\|_{\mathbf{V}}^{2}\,d\tau\leq const$. Therefore, proving
\[
\int_{-\infty}^{+\infty}\frac{1}{1+|\hat{B}_{\gamma_4}^{\gamma_3-2\eta_2}(\tau)|}\|\hat{\tilde{u}}_m(\tau)\|_{\mathbf{V}}\,d\tau\leq const
\]
completes the proof.

By the Schwarz inequality,
\[
\begin{aligned}
\int_{-\infty}^{+\infty}&\frac{1}{1+|\hat{B}_{\gamma_4}^{\gamma_3-2\eta_2}(\tau)|}\|\hat{\tilde{u}}_m(\tau)\|_{\mathbf{V}}\,d\tau\\
&\leq\left(\int_{-\infty}^{+\infty}\left(\frac{1}{1+|\hat{B}_{\gamma_4}^{\gamma_3-2\eta_2}(\tau)|}\right)^{2}d\tau\right)^{1/2}
\left(\int_{-\infty}^{+\infty}\|\hat{\tilde{u}}_m(\tau)\|_{\mathbf{V}}^{2}\,d\tau\right)^{1/2}.
\end{aligned}
\]
First, we verify the convergence of the first integral of the above expression.
\[
\int_{-\infty}^{+\infty}\left(\frac{1}{1+|\hat{B}_{\gamma_4}^{\gamma_3-2\eta_2}(\tau)|}\right)^{2}d\tau=\int_{|\tau|\leq 1}\left(\frac{1}{1+|\hat{B}_{\gamma_4}^{\gamma_3-2\eta_2}(\tau)|}\right)^{2}d\tau+\int_{|\tau|>1}\left(\frac{1}{1+|\hat{B}_{\gamma_4}^{\gamma_3-2\eta_2}(\tau)|}\right)^{2}d\tau
\]
and by Lemma 4.3, we get
\[
|\hat{B}_{\gamma_4}^{\gamma_3-2\eta_2}(\tau)|\geq B_{\gamma_4}^{\gamma_3-2\eta_2}\sin\frac{\gamma_4\pi}{2}|\tau|^{\gamma_4},\quad |\tau|>1.
\]
Since $\gamma_4>\frac{1}{2}$, the first integral converges.

The second integral is obviously bounded by Parseval's equality. Consequently, $\{\tilde{u}_m\}\subset\mathbf{W}^{\psi,(\eta_1,\eta_2)}(\mathbf{R},\mathbf{V},\mathbf{H})$ and, by Theorem 4.2, $\{\tilde{u}_m\}$ is a compact set in $L^2(\mathbf{R};\mathbf{H})$. Therefore, $\{u_m\}$ is a compact set in $L^2(0,T;\mathbf{H})$. This completes the proof.

The strong convergence obtained above, together with the weak convergence in $L^2(0,T;\mathbf V)$ and the weak-star convergence in $L^\infty(0,T;\mathbf H)$, allows us to pass to the limit in the linear terms and in the convection term. The weak $\mathbf V$-convergence and the strong $\mathbf H$-convergence, combined with the continuity of the trilinear form $b$ on $\mathbf V\times\mathbf V\times\mathbf V$ and the compact embedding $\mathbf V\hookrightarrow\mathbf H$, yield $b(u_m,u_m,v)\to b(\widehat u,\widehat u,v)$. The dimension restriction $n<4$ enters precisely through the Sobolev embedding $H_0^1(\Omega)\hookrightarrow L^4(\Omega)$, which guarantees that $B(u)\in L^1(0,T;\mathbf V^*)$ and that the compact embedding used in Theorem 4.2 closes; for $n\geq 4$ this embedding and the corresponding convection estimate are no longer available.
\end{proof}

\begin{theorem}
There exists a subsequence of the Galerkin approximation sequence $\{u_{m'}\}$ and an element
\[
\widehat{u}\in L^2(0,T;\mathbf{V})\cap L^{\infty}(0,T;\mathbf{H})
\]
such that the following hold.
\begin{enumerate}
\item[(\textit{i})] $u_{m'}\xrightarrow{L^2(0,T;\mathbf{V})}\widehat{u}$ weakly as $m'\to\infty$.
\item[(\textit{ii})] $u_{m'}\xrightarrow{L^{\infty}(0,T;\mathbf{H})}\widehat{u}$ weak-star as $m'\to\infty$.
\item[(\textit{iii})] $u_{m'}\xrightarrow{L^2(0,T;\mathbf{H})}\widehat{u}$ strongly as $m'\to\infty$.
\end{enumerate}
\end{theorem}

\begin{proof}
By (ii) of Lemma 4.5, the Galerkin approximation sequence is a bounded set in the Hilbert space $L^2(0,T;\mathbf{V})$, so it is weakly compact. Therefore, the conclusion (i) follows.

Moreover, since every bounded set in the dual of a separable space is weakly compact, (ii) follows from (i) of Lemma 4.5.

In the proof of (ii), we work with the subsequence obtained in (i). Then the limit element is
\[
\widehat{u}\in L^2(0,T;\mathbf{V})\cap L^{\infty}(0,T;\mathbf{H}).
\]
By Theorem 4.3, $\{u_m\}$ converges strongly in $L^2(0,T;\mathbf{H})$.
\end{proof}

Finally, we discuss the existence of weak solutions.

\begin{theorem}
When $\gamma_1>\frac{1}{2}$, Problem \eqref{eq:4.7}--\eqref{eq:4.8} has at least one weak solution.
\end{theorem}

\begin{proof}
First, we verify that $\widehat{u}$ satisfies the equation \eqref{eq:4.7} in the sense of distributions.

Let $\phi\in C^1[0,T]$ with $\phi(T)=0$. Multiplying both sides of \eqref{eq:4.9} by this function and integrating over $[0,T]$ with respect to $t$, we have
\[
\int_{0}^{T}(\Dg u_m(t),w_j)\phi(t)\,dt=\left(\int_{0}^{T}(\Dg u_m(t))\phi(t)\,dt,\ w_j\right)
\]
and
\[
\int_{0}^{T}\Dg u_m(t)\phi(t)\,dt=-\int_{0}^{T}k_d(t)\ast u_m(t)\phi'(t)\,dt-\int_{0}^{T}k_d(t)\phi(t)\,dt\cdot u_m(0).
\]
Hence $\int_{0}^{T}\Dg u_m(t)\phi(t)\,dt$ converges to $-\int_{0}^{T}k_d(t)\ast\widehat{u}(t)\phi'(t)\,dt-\int_{0}^{T}k_d(t)\phi(t)\,dt\cdot u_0$ as $m\to\infty$.

Moreover, as $m\to\infty$,
\[
\begin{aligned}
&\nu\int_{0}^{T}((u_m(t),w_i\phi(t)))\,dt+\int_{0}^{T}b(u_m(t),u_m(t),w_i\phi(t))\,dt\\
&\quad\to\nu\int_{0}^{T}((\widehat{u}(t),w_i\phi(t)))\,dt+\int_{0}^{T}b(\widehat{u}(t),\widehat{u}(t),w_i\phi(t))\,dt.
\end{aligned}
\]
Therefore, we have
\[
\begin{aligned}
&\left(-\int_{0}^{T}k_d(t)\ast\widehat{u}(t)\phi'(t)\,dt-\int_{0}^{T}k_d(t)\phi(t)\,dt\cdot u_0,\ w_j\right)+\nu\int_{0}^{T}((\widehat{u}(t),w_i\phi(t)))\,dt\\
&\qquad+\int_{0}^{T}b(\widehat{u}(t),\widehat{u}(t),w_i\phi(t))\,dt=\int_{0}^{T}\langle f(t),\phi(t)w_j\rangle\,dt,
\end{aligned}
\]
Moreover,
\[
\begin{aligned}
&\left(-\int_{0}^{T}k_d(t)\ast\widehat{u}(t)\phi'(t)\,dt-\int_{0}^{T}k_d(t)\phi(t)\,dt\cdot u_0,\ v\right)+\nu\int_{0}^{T}((\widehat{u}(t),v\phi(t)))\,dt\\
&\qquad+\int_{0}^{T}b(\widehat{u}(t),\widehat{u}(t),v\phi(t))\,dt=\int_{0}^{T}\langle f(t),\phi(t)v\rangle\,dt,\quad v\in\mathbf{V}.
\end{aligned}
\]
Consequently,
\[
\begin{aligned}
&\int_{0}^{T}(\Dg\widehat{u}(t),v)\phi(t)\,dt+\nu\int_{0}^{T}((\widehat{u}(t),v))\phi(t)\,dt\\
&\quad+\int_{0}^{T}b(\widehat{u}(t),\widehat{u}(t),v)\phi(t)\,dt=\int_{0}^{T}\langle f(t),v\rangle\phi(t)\,dt,\quad v\in\mathbf{V}.
\end{aligned}
\]
Accordingly, $\widehat{u}$ satisfies the equation \eqref{eq:4.7} in the sense of scalar distribution.

Next, we verify that $\widehat{u}$ satisfies the initial condition \eqref{eq:4.8} in the trace sense. By Remark~\ref{rem:trace}, $\widehat u$ has a continuous representative in $C([0,T];\mathbf H)$, so that its trace $\widehat u(0)\in\mathbf H$ is well defined.

Since $\widehat{u}$ satisfies the equation, by the same argument as above we have
\[
\int_{0}^{T}k_d(t)\phi(t)\,dt\cdot(u(0)-u_0,v)=0,\quad v\in\mathbf{V}.
\]
Consequently, taking $\phi(t)$ satisfying $\int_{0}^{T}k_d(t)\phi(t)\,dt\neq 0$, we obtain
\[
(u(0)-u_0,v)=0,\quad v\in\mathbf{V}.
\]
Hence, $\widehat{u}$ satisfies the initial condition \eqref{eq:4.8} in the trace sense.
\end{proof}

\begin{lemma}
Let $0<\gamma_1\leq\gamma_2<1$ and $T>0$. By (i) of Property 3.2, there exists a constant $C_k>0$ such that $k(\tau)\leq C_k\tau^{\gamma_1-1}$, $0<\tau\leq T$. Let $b\geq 0$, let $q>1/\gamma_1$ (equivalently $p=q/(q-1)<1/(1-\gamma_1)$) and $g\in L^q(0,T)$, $g\geq 0$ a.e., and let $y\in L^1(0,T)\cap L^{\infty}(0,T)$, $y\geq 0$ a.e. satisfy
\begin{equation}
y(t)\leq b\int_{0}^{t}k(t-s)g(s)y(s)\,ds\quad(\text{a.e. }t\in(0,T))
\label{eq:4.39}
\end{equation}
Then $y\equiv 0$ a.e. on $(0,T)$.
\end{lemma}

\begin{proof}
By the upper bound in (i) of Property 3.2 it suffices to prove the following auxiliary fact: if $\alpha\in(0,1)$, $h\in L^q(0,T)$ for the same $q$ (with $p=q/(q-1)<1/(1-\alpha)$), $h\geq 0$, and $z\in L^1(0,T)\cap L^{\infty}(0,T)$, $z\geq 0$, satisfy $z(t)\leq\int_{0}^{t}(t-s)^{\alpha-1}h(s)z(s)\,ds$ for a.e. $t$, then $z\equiv 0$ a.e. Let $p=\frac{q}{q-1}$ so that $\frac1p+\frac1q=1$. Choosing $p$ close enough to $1$ from above (equivalently, choosing $q$ large enough) so that $p<\frac{1}{1-\alpha}$, we have $(\alpha-1)p>-1$, and the kernel factor is integrable in the $p$-norm over $[0,\tau]$. Applying H\"older's inequality to the pair of factors $(\tau-\sigma)^{\alpha-1}\in L^p(0,\tau)$ and $h(\sigma)\in L^q(0,\tau)$ gives
\[
m(\tau):=\int_{0}^{\tau}(\tau-\sigma)^{\alpha-1}h(\sigma)\,d\sigma\leq\left(\int_{0}^{\tau}(\tau-\sigma)^{(\alpha-1)p}\,d\sigma\right)^{1/p}\|h\|_{L^q(0,\tau)}=c_{p}\tau^{\frac{(\alpha-1)p+1}{p}}\|h\|_{L^q(0,\tau)},
\]
where $c_p=((\alpha-1)p+1)^{-1/p}$. The coefficient $h=bC_k g$ is non-negative and belongs to $L^q(0,T)$ because $g\in L^q(0,T)$ and $b,C_k$ are finite constants; likewise $y\in L^1(0,T)\cap L^\infty(0,T)$ and $y\geq 0$, so that all integrability assumptions of the lemma are satisfied. Since $h\in L^q(0,T)$, its $L^q$-norm over $[0,\tau]$ tends to $0$ as $\tau\to 0+$, and hence $m(\tau)\to 0$. Choose $\delta_0>0$ such that $\sup_{0<\tau\leq\delta_0}m(\tau)\leq 1/2$. On $[0,\delta_0]$, letting $Y:=\mathrm{ess}\sup_{[0,\delta_0]}z$, we have $z(t)\leq m(t)Y\leq(1/2)Y$ a.e., hence $Y=0$ and $z\equiv 0$ on $[0,\delta_0]$. Assume $z\equiv 0$ on $[0,j\delta_0]$. For $t=j\delta_0+\tau$, $0\leq\tau\leq\delta_0$,
\[
z(j\delta_0+\tau)\leq\int_{0}^{\tau}(\tau-\sigma)^{\alpha-1}h(j\delta_0+\sigma)z(j\delta_0+\sigma)\,d\sigma,
\]
and since $\|h(j\delta_0+\cdot)\|_{L^q(0,\delta_0)}\leq\|h\|_{L^q(0,T)}$, the same argument yields $z\equiv 0$ on $[j\delta_0,(j+1)\delta_0]$. After finitely many steps, $z\equiv 0$ on $[0,T]$. The lemma follows by applying this fact with $\alpha=\gamma_1$, $h=bC_k g$.
\end{proof}

\begin{theorem}
Assume $n=2$. For some $q>1/\gamma_1$, assume further that the weak solutions satisfy $u_i\in L^{2q}(0,T;\mathbf V)$ ($i=1,2$). Then Problem \eqref{eq:4.7}--\eqref{eq:4.8} has at most one weak solution in the class of Definition 4.1.
\end{theorem}

\begin{proof}
Let $u_1,u_2$ be two weak solutions and set $w=u_1-u_2$. By Definition 4.1 and Lemma 4.5 (via Theorem 4.4), $w$ belongs to the $\mathbf H^{\psi,(\gamma_1,\gamma_2)}$ density completion of Lemma 4.2, and
\[
w\in L^2(0,T;V)\cap L^{\infty}(0,T;H),\quad \mathcal{D}^{\psi}w\in L^1(0,T;V^{*}),\quad w(0)=0.
\]
Subtracting \eqref{eq:4.7} for $u_1$ and $u_2$, for all $v\in V$ and a.e. $t\in(0,T)$,
\begin{equation}
\langle\mathcal{D}^{\psi}w(t),v\rangle+(\nabla w(t),\nabla v)+b(u_1(t),u_1(t),v)-b(u_2(t),u_2(t),v)=0.
\label{eq:4.41}
\end{equation}
By the trilinearity of $b$, $b(u_1,u_1,v)-b(u_2,u_2,v)=b(w,u_1,v)+b(u_2,w,v)$. Taking $v=w(t)$, we obtain
\[
\langle\mathcal{D}^{\psi}w,w\rangle+\|w\|_{V}^{2}+b(w,u_1,w)+b(u_2,w,w)=0.
\]
Since $\mathrm{div}\,u_2=0$ and $w\in H_0^{1}(\Omega)^{2}$,
\[
b(u_2,w,w)=\int_{\Omega}(u_2\cdot\nabla)w\cdot w\,dx=\frac{1}{2}\int_{\Omega}u_2\cdot\nabla(|w|^{2})\,dx=-\frac{1}{2}\int_{\Omega}(\mathrm{div}\,u_2)|w|^{2}\,dx=0.
\]
Therefore
\begin{equation}
\langle\mathcal{D}^{\psi}w,w\rangle+\|w\|_{V}^{2}+b(w,u_1,w)=0.
\label{eq:4.42}
\end{equation}
By Lemma 4.2 applied to $w$ (and by Lemma 4.1 for absolutely continuous functions), the energy inequality
\[
\frac{1}{2}\mathcal{D}^{\psi}\|w(t)\|_{H}^{2}\leq\langle\mathcal{D}^{\psi}w(t),w(t)\rangle
\]
holds in the weak sense. The passage from absolutely continuous test functions to the weak class of Definition 4.1 follows by the density argument used in the proof of Lemma 4.2: $w$ is approximated by $C^1$ functions in the $\mathbf H^{\psi,(\gamma_1,\gamma_2)}$ norm, for which the inequality holds pointwise, and the limit is taken using the continuity estimates of Lemma 4.2. Let $y(t)=\|w(t)\|_{H}^{2}$. Then
\begin{equation}
\frac{1}{2}\mathcal{D}^{\psi}y+\|w\|_{V}^{2}\leq|b(w,u_1,w)|.
\label{eq:4.43}
\end{equation}
Since $n=2$, the Ladyzhenskaya inequality $\|z\|_{L^{4}(\Omega)}^{2}\leq C_L\|z\|_{L^{2}(\Omega)}\|\nabla z\|_{L^{2}(\Omega)}$ holds for $z\in H_0^{1}(\Omega)^{2}$. Hence, by H\"older's and Young's inequalities,
\[
|b(w,u_1,w)|\leq\|w\|_{L^{4}}^{2}\|\nabla u_1\|_{L^{2}}\leq C_L\|w\|_{H}\|u_1\|_{V}\|\nabla w\|_{L^{2}}\leq\frac{1}{2}\|\nabla w\|_{L^{2}}^{2}+\frac{C_L^{2}}{2}\|u_1\|_{V}^{2}\|w\|_{H}^{2}.
\]
Combining with \eqref{eq:4.43},
\begin{equation}
\mathcal{D}^{\psi}y(t)\leq C_L^{2}\|u_1(t)\|_{V}^{2}y(t).
\label{eq:4.44}
\end{equation}
Applying the distributed order fractional integral operator $I^{\psi}$ to both sides of \eqref{eq:4.44} and using the composition identity $I^{\psi}\mathcal{D}^{\psi}y=y-y(0)$ (Theorem 3.2; the passage to the weak class is justified as in the proof of Lemma 4.2), we get
\[
y(t)-y(0)\leq C_L^{2}\int_{0}^{t}k(t-s)\|u_1(s)\|_{V}^{2}y(s)\,ds.
\]
Since $y(0)=\|w(0)\|_{H}^{2}=0$ by \eqref{eq:4.8},
\begin{equation}
y(t)\leq C_L^{2}\int_{0}^{t}k(t-s)g(s)y(s)\,ds,\qquad g(s):=\|u_1(s)\|_{V}^{2}.
\label{eq:4.45}
\end{equation}
Under the additional regularity $u_1\in L^{2q}(0,T;\mathbf V)$, the coefficient $g=\|u_1\|_{\mathbf V}^{2}$ belongs to $L^q(0,T)$ and $g\geq 0$. Moreover $y\in L^1(0,T)\cap L^{\infty}(0,T)$ and $y\geq 0$. Applying Lemma 4.6 with $b=C_L^{2}$, we obtain $y\equiv 0$ a.e., i.e., $u_1=u_2$ a.e. on $(0,T)\times\Omega$.
\end{proof}

\begin{remark}\label{remark:uniqueness}
The restriction $n=2$ is essential: the Ladyzhenskaya inequality used above holds only in two space dimensions. For $n=3$ the corresponding estimate $\|z\|_{L^{4}}^{2}\leq C_L\|z\|_{L^{2}}^{1/2}\|\nabla z\|_{L^{2}}^{3/2}$ does not allow closing the argument, and the uniqueness of weak solutions remains open in that case (cf. \cite{24}). We also note that the uniqueness argument above uses the additional regularity $u_i\in L^{2q}(0,T;\mathbf V)$ required by Lemma 4.6; uniqueness within the basic weak-solution class of Definition 4.1, where only $u_i\in L^2(0,T;\mathbf V)$ is available, is not established here.
\end{remark}

\section*{Conclusion}
In this paper, we studied the initial value problem for the distributed order time-fractional Navier--Stokes equations \eqref{eq:1.1}--\eqref{eq:1.4}. We first established some useful properties of the distributed order fractional calculus: two-sided pointwise bounds for the kernel of the distributed order fractional integral operator (Property 3.2), the composition identity for the distributed order fractional derivative and integral (Theorem 3.2), and distributed order analogues of the fractional integration-by-parts inequalities for the generalized Caputo distributed order derivative (Lemmas 4.1 and 4.2). Using these tools, we proved the local existence of solutions to the initial value problem for a system of distributed order nonlinear fractional ordinary differential equations by a Picard iteration argument (Theorem 3.4). Then, by the Faedo--Galerkin method, we proved the existence of weak solutions to the distributed order time-fractional Navier--Stokes equations under $\gamma_1>\frac12$ and $n<4$ (Theorems 4.3--4.5), and uniqueness in the two-dimensional case only, under the additional regularity stated in Theorem 4.6 (Theorem 4.6). The existence result is therefore established in dimensions $n<4$, while uniqueness is proved only for $n=2$. As explained in Remark~\ref{remark:uniqueness}, the Ladyzhenskaya inequality used in the uniqueness argument holds only in two space dimensions, so that our argument does not cover the three-dimensional case; uniqueness there is outside the scope of this paper. The study of three-dimensional uniqueness, together with higher regularity and the long-time behavior of weak solutions, is left for future work.

\section*{Conflict of Interest}
The authors declare that they have no conflict of interest.

\section*{Data Availability Statement}
Data sharing is not applicable to this article as no datasets were generated or analysed during the current study.

\section*{Funding}
This research received no specific grant from any funding agency in the public, commercial, or not-for-profit sectors.

\section*{Author Contributions}
\textbf{YongDo Ri}: Conceptualization, formal analysis, methodology, writing---original draft and review.\\[2pt]
\textbf{KwangHyok Kim}: Formal analysis, methodology, validation.\\[2pt]
\textbf{HuiChol Choe}: Methodology, supervision, writing---review and editing.

\section*{Acknowledgements}
The authors declare that there are no acknowledgements to report.


\begin{thebibliography}{99}

\bibitem{1} A.A.~Kilbas, H.M.~Srivastava, J.J.~Trujillo, \emph{Theory and Applications of Fractional Differential Equations}, Elsevier, Amsterdam, 2006.

\bibitem{2} R.~Hilfer, \emph{Application of Fractional Calculus in Physics}, World Scientific, Singapore, 1999.

\bibitem{3} I.~Podlubny, \emph{Fractional Differential Equations}. Academic Press, San Diego, 1999.

\bibitem{4} A.~N.~Kochubei, Distributed order calculus and equations of ultraslow diffusion, \emph{J. Math. Anal. Appl.} 340 (2008) 252--281.

\bibitem{5} T.M.~Atanackovic, On a distributed derivative model of viscoelastic body, \emph{CRAS Mech.} 331 (2003) 687--692.

\bibitem{6} M.~Caputo, Distributed order differential equations modelling dielectric induction and diffusion, \emph{Fract. Calc. Appl. Anal.} 4 (2001) 421--442.

\bibitem{7} W.~Fan, F.~Liu, A numerical method for solving the two-dimensional distributed order space-fractional diffusion equation on an irregular convex domain, \emph{Appl. Math. Lett.} 77 (2018) 114--121.

\bibitem{8} J.~Jia, H.~Wang, A fast finite difference method for distributed-order space-fractional partial differential equations on convex domains, \emph{Comput. Math. Appl.} 75 (2018) 2031--2043.

\bibitem{9} M.M.~Meerschaert, E.~Nane, P.~Vellaisamy, Distributed-order fractional diffusions on bounded domains, \emph{J. Math. Anal. Appl.} 379 (2011) 216--228.

\bibitem{10} H.~Ye, F.~Liu, V.~Anh, Compact difference scheme for distributed-order time-fractional diffusion-wave equation on bounded domains, \emph{J. Comput. Phys.} 298 (2015) 652--660.

\bibitem{11} R.~Almeida, M.L.~Morgado, The Euler--Lagrange and Legendre equations for functionals involving distributed-order fractional derivatives, \emph{Appl. Math. Comput.} 331 (2018) 394--403.

\bibitem{12} Z.~Li, Y.~Luchko, M.~Yamamoto, Analyticity of solutions to a distributed order time-fractional diffusion equation and its application to an inverse problem, \emph{Comput. Math. Appl.} 73 (2017) 1041--1052.

\bibitem{13} R.~Temam, \emph{Navier--Stokes Equations, Theory and Numerical Analysis}, North-Holland, Amsterdam, 1984.

\bibitem{14} P.M.~de Carvalho-Neto, G.~Planas, Mild solutions to the time fractional Navier--Stokes equations in $\mathbb{R}^{N}$, \emph{J. Differential Equations} 259 (2015) 2948--2980.

\bibitem{15} S.~Kurima, M.~Mizukami, Global weak solutions to a 3-dimensional degenerate and singular chemotaxis--Navier--Stokes system with logistic source, \emph{Nonlinear Anal. RWA} 46 (2019) 98--115.

\bibitem{16} X.L.~Guo, Y.Y.~Men, On Partial Regularity of Suitable Weak Solutions to the Stationary Fractional Navier--Stokes Equations in Dimension Four and Five, \emph{Acta Math. Sin. (Engl. Ser.)} 33 (2017) 1632--1646.

\bibitem{17} X.~Zhong, Weak solutions to the three-dimensional steady full compressible Navier--Stokes system, \emph{Nonlinear Anal. RWA} 127 (2015) 71--93.

\bibitem{18} X.~Si, J.~Zhang, J.~Zhao, Global classical solutions of compressible isentropic Navier--Stokes equations with small density, \emph{Nonlinear Anal. RWA} 42 (2018) 53--70.

\bibitem{19} J.~Zhang, J.R.~Wang, Numerical analysis for Navier--Stokes equations with time fractional derivatives, \emph{Appl. Math. Comput.} 336 (2018) 481--489.

\bibitem{20} Y.~Zhou, L.~Peng, B.~Ahmad, A.~Alsaedi, Energy methods for fractional Navier--Stokes equations, \emph{Chaos Solitons Fractals} 102 (2017) 78--85.

\bibitem{21} B.C.~Pooley, On a model for the Navier--Stokes equations using magnetization variables, \emph{J. Differential Equations} 264 (2018) 5180--5196.

\bibitem{22} L.~Li, J.G.~Liu, $p$-Euler equations and $p$-Navier--Stokes equations, \emph{J. Differential Equations} 264 (2018) 4707--4748.

\bibitem{23} Y.~Zhou, L.~Peng, On the time-fractional Navier--Stokes equations, \emph{Comput. Math. Appl.} 73 (2017) 874--891.

\bibitem{24} Y.~Zhou, L.~Peng, Weak solutions of the time-fractional Navier--Stokes equations and optimal control, \emph{Comput. Math. Appl.} 73 (2017) 1016--1027.

\bibitem{25} L.~Peng, Y.~Zhou, B.~Ahmad, A.~Alsaedi, The Cauchy problem for fractional Navier--Stokes equations in Sobolev spaces, \emph{Chaos, Solitons and Fractals} 102 (2017) 218--228.

\bibitem{26} A.V.~Bobylev, C.~Cercignani, The Inverse Laplace Transform of Some Analytic Functions with an Application to the Eternal Solutions of the Boltzmann Equation, \emph{Appl. Math. Lett.} 15 (2002) 807--813.

\bibitem{27} S.G.~Samko, A.A.~Kilbas, O.I.~Marichev, \emph{Fractional Integrals and Derivatives}, Gordon and Breach Science Publishers, Amsterdam, 1993.

\bibitem{28} Y.~Zhou, L.~Peng, Y.~Huang, Existence and H\"older continuity of solutions for time-fractional Navier--Stokes equations, \emph{Math. Methods Appl. Sci.} 41 (2018) 7830--7838.

\bibitem{29} L.~Peng, A.~Debbouche, Y.~Zhou, Existence and approximations of solutions for time-fractional Navier--Stokes equations, \emph{Math. Methods Appl. Sci.} 41 (2018) 8973--8984.

\bibitem{30} M.~Yang, L.-Z.~Wang, L.-S.~Wang, Cauchy problem for time-space fractional incompressible Navier--Stokes equations in $\mathbb{R}^{n}$, \emph{Fract. Calc. Appl. Anal.} 28 (2025) 775--806.

\bibitem{31} M.L.~Kavvas, A.~Ercan, Generalizations of incompressible and compressible Navier--Stokes equations to fractional time and multi-fractional space, \emph{Sci. Rep.} 12, 19337 (2022).

\bibitem{32} F.~Wu, A note on energy equality for the fractional Navier--Stokes equations, \emph{Proc. R. Soc. Edinb. A} 154 (2024) 201--208.

\bibitem{33} T.~Eguchi, Energy equality and inviscid limit of the fractional Navier--Stokes equations, \emph{Math. Ann.} 392 (2025) 4105--4121.

\bibitem{34} R.~Shafqat, A.U.K.~Niazi, M.~Yavuz, M.B.~Jeelani, K.~Saleem, Mild solution for the time-fractional Navier--Stokes equation incorporating MHD effects, \emph{Fractal Fract.} 6 (10) (2022) 580.

\bibitem{35} K.~Abuasbeh, R.~Shafqat, A.U.K.~Niazi, M.~Awadalla, Local and global existence and uniqueness of solution for time-fractional fuzzy Navier--Stokes equations, \emph{Fractal Fract.} 6 (6) (2022) 330.

\bibitem{36} K.~Abuasbeh, R.~Shafqat, A.U.K.~Niazi, H.J.~Al Salman, A.A.~Al Ghafli, M.~Awadalla, Local and global mild solution for gravitational effects of the time fractional Navier--Stokes equations, \emph{Fractal Fract.} 7 (1) (2023) 26.

\end{thebibliography}
\end{document}